\documentclass[10pt,reqno]{amsart}
\usepackage[T1]{fontenc}
\usepackage{lmodern,microtype,amsmath,amssymb,mathtools,booktabs}
\usepackage{tikz}
\tikzset{
  orth arrow/.style={-stealth,line width=0.55pt},
  orth path/.style={draw=black,line width=0.85pt,
                   line cap=round,line join=round},
  orth guide/.style={draw=black!36,line width=0.45pt},
  orth vertex/.style={circle,fill=black,inner sep=1.15pt},
  orth brace/.style={draw=black!65,line cap=round}
}
\newcommand{\OrthBrace}[3]{%
  \begin{scope}[shift={(#1,7.65)}]
    \draw[orth brace] (0,0) .. controls (0,.095) and (.12,.095) .. (.25,.095)
      -- ({#2/2-.26},.095)
      .. controls ({#2/2-.1},.095) and ({#2/2},.095) .. ({#2/2},.19)
      .. controls ({#2/2},.095) and ({#2/2+.1},.095) .. ({#2/2+.26},.095)
      -- ({#2-.25},.095)
      .. controls ({#2-.12},.095) and (#2,.095) .. (#2,0);
    \node[above=4pt] at ({#2/2},0) {$#3$};
  \end{scope}%
}
\newcommand{\OrthFigureCell}[4][]{%
  \draw[line width=0.55pt,#1] (#2,#3) rectangle ++(1,1);
  \node[inner sep=0pt] at ({#2+0.5},{#3+0.5}) {$#4$};
}
\usepackage[a4paper,hmargin=26.5mm,vmargin=21mm]{geometry}
\AtBeginDocument{%
  \setlength{\parskip}{.9\baselineskip plus 1pt minus 1pt}%
  \setlength{\parindent}{0pt}%
}
\usepackage[hidelinks,pdftitle={Vacillating tableaux, evacuation and reversal: a proof of Rubey's conjecture},pdfauthor={Guillaume Lecomte}]{hyperref}

\newcommand{\tablefont}{\fontsize{9.6}{11.6}\selectfont}
\DeclareMathSizes{10}{10}{7}{6}
\DeclareMathSizes{9.6}{9.6}{7}{6}
\DeclareMathSizes{8}{8}{6}{6}
\DeclareMathSizes{7}{7}{6}{6}
\newtheorem{theorem}{Theorem}[section]
\newtheorem{lemma}[theorem]{Lemma}
\newtheorem{proposition}[theorem]{Proposition}
\newtheorem{corollary}[theorem]{Corollary}
\theoremstyle{definition}
\newtheorem{definition}[theorem]{Definition}
\newtheorem{example}[theorem]{Example}
\theoremstyle{remark}
\newtheorem{remark}[theorem]{Remark}
\numberwithin{equation}{section}

\newcommand{\AI}{\mathrm{AI}}
\newcommand{\Orb}{\operatorname{Orth}}
\newcommand{\SST}{\operatorname{SST}}
\newcommand{\SYT}{\operatorname{SYT}}
\newcommand{\RS}{\operatorname{RS}}
\newcommand{\sh}{\operatorname{sh}}
\newcommand{\ev}{\operatorname{ev}}
\newcommand{\rev}{\operatorname{rev}}
\newcommand{\rowword}{\operatorname{row}}
\newcommand{\col}{\operatorname{col}}
\newcommand{\id}{\operatorname{id}}
\newcommand{\ex}{\operatorname{ex}}
\newcommand{\pa}{\mathsf A}
\newcommand{\Kw}{\mathsf K}
\newcommand{\du}{\widehat U^{\imath}}
\newcommand{\Ai}{\mathbf A_\infty}
\newcommand{\e}{\mathbf e}
\newcommand{\ind}{\mathbf 1}
\newcommand{\tilB}{\widetilde B}
\newcommand{\cO}{\mathcal O}
\newcommand{\cT}{\mathcal T}
\newcommand{\doi}[1]{\href{https://doi.org/#1}{doi:#1}}
\renewcommand{\arraystretch}{1.09}
\allowdisplaybreaks[1]

\title[Vacillating tableaux, evacuation and reversal]{Vacillating tableaux, evacuation and reversal:\\ a proof of Rubey's conjecture}
\author{Guillaume Lecomte}
\thanks{Paris, France.\newline Email: \href{mailto:guillaume.lecomteexed@edu.executive.em-lyon.com}{\nolinkurl{guillaume.lecomteexed@edu.executive.em-lyon.com}}.\newline ORCID: \href{https://orcid.org/0009-0003-3532-3379}{0009-0003-3532-3379}.}

\newcommand{\Osc}{\operatorname{Osc}}
\newcommand{\cP}{\mathcal P}
\newcommand{\SO}{\mathrm{SO}}
\newcommand{\GL}{\mathrm{GL}}
\newcommand{\Oo}{\mathrm O}
\newcommand{\ins}{\mathrel{\leftarrow_{\mathrm c}}}
\newcommand{\Eop}{\widetilde E}
\newcommand{\Fop}{\widetilde F}
\newcommand{\head}[1]{\par\noindent\textbf{#1.}\enspace\ignorespaces}
\theoremstyle{plain}
\newtheorem{mainresult}{Theorem}

\newcommand{\Oh}{\mathcal O_N}
\newcommand{\Pord}{P_{\RS}}
\newcommand{\Qord}{Q_{\RS}}
\newcommand{\word}[1]{w_{#1}}
\newcommand{\UD}{\mathbin{\triangle}}
\newcommand{\Tset}{\cT_N^{\mathrm u}}
\newcommand{\myw}{w_{\ev T}}
\theoremstyle{definition}

\begin{document}
\begin{abstract}
Vacillating tableaux are lattice paths in the Weyl chamber of the
orthogonal group. Rubey conjectured that Jagenteufel's bijection between
Riordan paths and standard tableaux turns Sch\"utzenberger evacuation into
path reversal, and Okada counted, in even dimension, the paths that end at a column. We show
that Proctor's orthogonal insertion of 1990 gives, in every dimension, a
bijection between standard tableaux with rows of equal parity and the paths that return to the origin,
which turns evacuation into reversal, and that, for paths with an arbitrary endpoint, it yields an
explicit branching bijection. The proof reads the shape after each step from the edges of a perfect
matching that cross the corresponding cut, and evacuation becomes the reflection of this matching.
In dimension three the bijection is Jagenteufel's, which proves Rubey's conjecture; we also obtain a
bijective proof of Okada's enumeration. We then explain these symmetries: Proctor's insertion is the
crystal limit of a canonical decomposition under the type AI quantum symmetric pair, which makes
Watanabe's recording map explicit and realizes evacuation by a reversal operator on invariant tensors.
\end{abstract}
\maketitle

\section{Introduction}

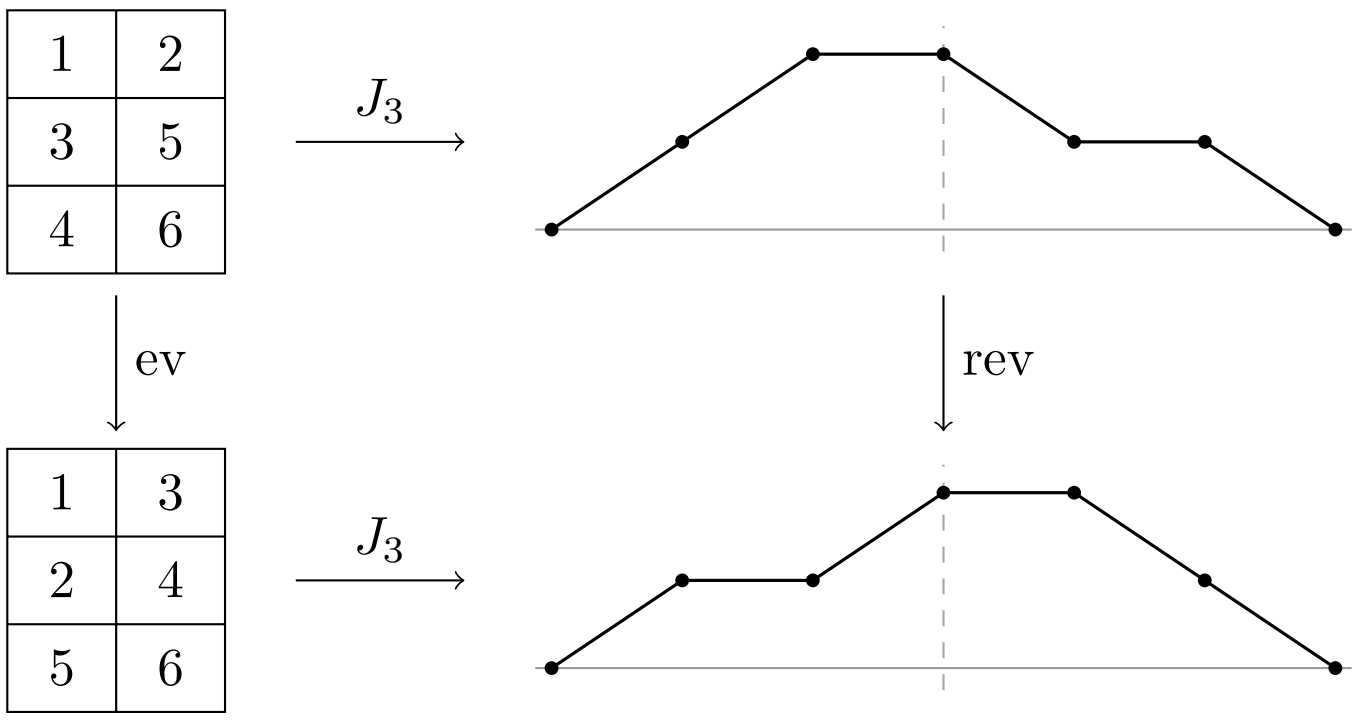
\begin{figure}[!htbp]
\centering
\begin{tikzpicture}[x=.72cm,y=.58cm]
\foreach \a/\b/\c/\d/\e/\f/\y in {1/2/3/5/4/6/0,1/3/2/4/5/6/-5}{
\begin{scope}[shift={(0,\y)}]
\draw[thin] (0,0) rectangle (2,3) (1,0)--(1,3) (0,1)--(2,1) (0,2)--(2,2);
\foreach \l/\x/\z in {\a/.5/2.5,\b/1.5/2.5,\c/.5/1.5,\d/1.5/1.5,\e/.5/.5,\f/1.5/.5}
\node at (\x,\z) {\(\l\)};
\draw[->] (2.65,1.5)--node[above]{\(J_3\)} (4.2,1.5);
\draw[black!40] (4.85,.5)--(12.35,.5);
\end{scope}}
\foreach \y in {0,-5}{
\begin{scope}[shift={(0,\y)}]
\draw[black!35,dashed] (8.6,.25)--(8.6,2.82);
\end{scope}}
\draw[semithick] (5,.5)--(6.2,1.5)--(7.4,2.5)--(8.6,2.5)--(9.8,1.5)--(11,1.5)--(12.2,.5);
\draw[semithick] (5,-4.5)--(6.2,-3.5)--(7.4,-3.5)--(8.6,-2.5)--(9.8,-2.5)--(11,-3.5)--(12.2,-4.5);
\foreach \x/\y in
{5/.5,6.2/1.5,7.4/2.5,8.6/2.5,9.8/1.5,11/1.5,12.2/.5,5/-4.5,6.2/-3.5,7.4/-3.5,8.6/-2.5,9.8/-2.5,11/-3.5,12.2/-4.5}
\fill (\x,\y) circle (1.3pt);
\draw[->] (1,-.25)--node[right]{\(\ev\)}(1,-1.8);
\draw[->] (8.6,-.25)--node[right]{\(\rev\)}(8.6,-1.8);
\end{tikzpicture}
\caption{Two standard tableaux exchanged by evacuation, and their Riordan paths
under $J_3$, exchanged by reversal. The dashed lines mark the axis of reflection.}
\label{fig:first}
\end{figure}

A Riordan path starts and ends at height zero, stays above or on the axis, and has steps $1,0,-1$,
horizontal steps being forbidden at height zero \cite{chendengyang}. Jagenteufel's bijection
$J_3$ \cite{jag18} matches the Riordan
paths of length $n$ with the standard Young tableaux with $n$ boxes and at most three rows whose
lengths, including zeros, have the same parity. It is the $\SO(3)$ case of a Sundaram-type correspondence
for vacillating tableaux \cite{jag18,jag19}. Figure~\ref{fig:first} shows two such tableaux and their paths. Sch\"utzenberger
evacuation \cite{schutzenberger,stanleyevac} takes the upper tableau to the lower one, and the lower path is the reflection of the
upper one. Rubey conjectured that this always happens \cite[Conj.~45]{jag18}, that is, that every standard
Young tableau $T$ with at most three rows whose lengths, including zeros, have the same parity satisfies
\begin{equation}\label{eq:rubey}
 J_3(\ev T)=\rev J_3(T),
\end{equation}
where $\rev$ reverses the order of the steps and changes their signs. For the vacillating tableaux of
$\SO(2k+1)$, Jagenteufel conjectured the same property for every $k$ \cite[Conj.~6.37]{jag19}.

\head{Notation} Fix $N\ge2$ and put $k=\lfloor N/2\rfloor$. Let $\Oh$ be the set of partitions $\mu$ whose first two columns
satisfy $c_1(\mu)+c_2(\mu)\le N$. These partitions label the irreducible representations of $\Oo_N$ that occur in
the tensor powers of the vector representation \cite{okada}. For $\mu\in\Oh$, let $\sigma\mu$ and $f\mu$ be obtained from $\mu$ by
replacing $c_1(\mu)$ by $N-c_1(\mu)$ and by $\min(c_1(\mu),N-c_1(\mu))$, respectively. An oscillating $N$-orthogonal
tableau of length $n$ is a sequence $\Gamma=(\mu_0,\ldots,\mu_n)$ of elements of $\Oh$ with
$\mu_0=\varnothing$ in which consecutive
shapes differ by one box \cite[\S2]{proctor}. We write $\Osc_n(\varnothing\to\mu)$ for the set
of those with $\mu_n=\mu$, and $f\Gamma$,
$\sigma\Gamma$ and $\rev\Gamma$ for the sequences $(f\mu_t)_t$, $(\sigma\mu_t)_t$ and
$(\mu_n,\ldots,\mu_0)$. For $N=2k+1$, the map $\Gamma\mapsto f\Gamma$ is
a bijection onto the vacillating tableaux of length $n$ in the Weyl chamber of type $B_k$ (Lemma~\ref{lem:lifts}).
Proctor's orthogonal insertion \cite{proctor} sends a word $w\in[N]^n$ to an $N$-orthogonal tableau $H(w)$ and to the
oscillating $N$-orthogonal tableau $\Gamma(w)$ formed by the shapes of $H(w_1\cdots w_t)$, $0\le t\le n$, and the map
$w\mapsto(H(w),\Gamma(w))$ is a bijection \cite[Thm.~3]{proctor}. The precise definitions are
recalled in Sections~\ref{sec:paths} and~\ref{sec:preliminary}.

For a standard tableau $T$ with $n$ boxes, let $\ev T$ denote its evacuation and set $w_T=u_n\cdots u_1$, where
$u_i$ is the row of $T$ containing $i$. For $\delta\in\{0,1\}$, let $\cT_N^\delta(n)$ be the set of standard tableaux with $n$
boxes and at most $N$ rows whose $N$ row lengths, zeros included, are all congruent to $\delta$ modulo~$2$. Put
$\Tset(n)=\cT_N^0(n)\sqcup\cT_N^1(n)$ and $D_\delta=(1^{\delta N})$.

\head{Main results} The first result gives, in every dimension, a bijection of the type considered by Jagenteufel
that turns evacuation into reversal.

\begin{mainresult}[Theorem~\ref{thm:A}]
Let $N\ge2$ and $\delta\in\{0,1\}$. The map $G_N(T)=\Gamma(\myw)$ is a bijection from
$\cT_N^\delta(n)$ onto $\Osc_n(\varnothing\to D_\delta)$, and
\[
 G_N(\ev T)=\sigma^\delta\rev G_N(T)\qquad(T\in\cT_N^\delta(n)).
\]
In particular, for $N=2k+1$, the map $F_N=f\circ G_N$ is a bijection from $\Tset(n)$ onto the vacillating
tableaux of length $n$ ending at $\varnothing$, and $F_N(\ev T)=\rev F_N(T)$.
\end{mainresult}

For $N=2k$, the folded path $fG_N(T)$ still reverses under evacuation. To recover $G_N(T)$ one
also needs the sign of $c_1-k$ on each excursion after the first (Lemma~\ref{lem:lifts}(c)). For
$N=3$, a bijection between Riordan paths and $\cT_3^{\mathrm u}(n)$ was
constructed by Jagenteufel \cite{jag18}, who thereby answered a question of Sundaram \cite{sundaramthesis}. For odd $N\ge5$,
Jagenteufel proposed a bijection and conjectured that it turns evacuation into reversal \cite[Conj.~6.37]{jag19}.
We do not know whether $F_N$ coincides with the bijection of \cite{jag19} for odd $N\ge5$. If it does, Theorem~A
implies that conjecture.

For an $N$-orthogonal tableau $P$, let $m_i(P)$ be the number of entries equal to $i$, and let $\varepsilon_i(P)$, $i<N$, be
the largest $r$ such that $\Eop_i^r$ does not annihilate the column word of $P$, where $\Eop_i$
is the crystal raising operator \cite{bumpschilling}. Section~\ref{sec:walks} gives an
equivalent two-letter rule.
For $\mu\in\Oh$ and a partition $\lambda$ with at most $N$ rows, let $\cP_N(\lambda,\mu)$ be the set of $N$-orthogonal tableaux
$P$ of shape $\mu$ such that
\[
 \varepsilon_i(P)\le\lambda_i-\lambda_{i+1}\quad(i<N),\qquad m_i(P)\equiv\lambda_i\pmod2\quad(i\le N).
\]

\begin{mainresult}[Theorem~\ref{thm:B} and Corollary~\ref{cor:read}]
Let $N\ge2$ and $\mu\in\Oh$. Undoing the insertions one at
a time along an oscillating $N$-orthogonal tableau gives a bijection
\[
 \Osc_n(\varnothing\to\mu)\longrightarrow
 \bigsqcup_{\lambda\vdash n,\ \ell(\lambda)\le N}\SYT(\lambda)\times\cP_N(\lambda,\mu),
\]
whose inverse sends $(Q,P)$ to the sequence of shapes obtained by inserting $w_Q$ into $P$, read backwards.
For $\mu=(1^m)$, $0\le m\le N$, the second component is determined by the first, and the first component
ranges over the standard tableaux with $n$ boxes and at most $N$ rows of which exactly $m$ rows have odd
length.
\end{mainresult}

Okada proved a family of equinumerations between oscillating tableaux and standard tableaux by
representation theory, and asked for bijective proofs \cite[Cor.~5.5]{okada}. Krattenthaler gave one for part~(1)
by growth diagrams \cite[Thm.~3]{krattenthaler}. Theorem~B, together with Lemma~\ref{lem:lifts}, gives bijective proofs of
parts~(2)--(4), including the weighted count in even dimension (Corollary~\ref{cor:okada}). It also identifies the
multiplicity of the simple $\Oo_N$-module of label $\mu$ in the simple $\GL_N$-module of highest weight $\lambda$ with
$|\cP_N(\lambda,\mu)|$ (Corollary~\ref{cor:mult}).

\begin{mainresult}[Theorem~\ref{thm:C}]
Jagenteufel's bijection satisfies $J_3=F_3$ on $\cT_3^{\mathrm u}(n)$. Consequently, every
$T\in\cT_3^{\mathrm u}(n)$ satisfies \eqref{eq:rubey}.
\end{mainresult}

Theorems~A and~C together prove Rubey's conjecture \cite[Conj.~45]{jag18}.

The proof of Theorem~A rests on a perfect matching. For a tableau $T$ with even rows, the shape of
$G_N(T)$ after $t$ steps is read from a perfect matching $m_T$ on $[n]$. Among the edges that cross the cut after
$t$, the largest union of $j$ families of pairwise crossing edges has as many edges as the first $j$ rows have
boxes, and evacuation reflects the matching (Theorem~\ref{thm:E}). As a consequence, reading $\Gamma(w)$ forwards
gives the ordinary recording tableau $\Qord(w)$ (Theorem~\ref{thm:record}).

The remaining results concern Watanabe's correspondence for the type AI quantum symmetric pair \cite{tableaux}.
Watanabe noted that the assignment $Q'\mapsto Q(Q')$ of his recording paths to ordinary recording tableaux
could be made more explicit, and suggested comparing his multiplicity sets with those of Jang and Kwon
\cite[end of \S4.3]{tableaux}. Theorem~\ref{thm:comparison} shows that the recording path of his
correspondence is $f\Gamma(w)$, with an
explicit rule for the signs in even dimension, and that the two recordings have the same fibres.
The end of Section~\ref{sec:comparison} describes $Q'\mapsto Q(Q')$ explicitly, and
Remark~\ref{rem:jk} carries out the comparison.
Proctor insertion is the crystal limit of a canonical decomposition of the tensor powers under the type
AI quantum symmetric pair, extended by a reflection (Theorem~\ref{thm:lift}). Finally, a reversal operator on
invariant tensors realizes evacuation, with sign $(-1)^{n(N-1)/2}$ on the crystal basis (Theorem~\ref{thm:reversal}), which
gives a second proof of the reversal property, independent of the matching.

\head{An example} We compute the upper path of Figure~\ref{fig:first} by Proctor insertion. Let $T=12/35/46$, where
slashes separate the rows, and write down the row containing each of $1,2,\ldots,6$. This gives $112323$. We
insert the letters from the right, one at a time. The first three steps use ordinary row insertion.
\[
 \varnothing
 \ \xrightarrow{\ 3\ }\ 3
 \ \xrightarrow{\ 2\ }\ \begin{matrix}2\\3\end{matrix}
 \ \xrightarrow{\ 3\ }\ \begin{matrix}2&3\\3&\end{matrix}
\]
The next letter $2$ displaces the $3$ in the first row, and ordinary insertion would put this $3$ at the end of the second row.
\[
 \begin{array}{c@{\qquad}c@{\qquad}c}
 \begin{matrix}2&3\\3&\end{matrix} &
 \begin{matrix}2&2\\3&3\end{matrix} &
 \begin{matrix}2&2\end{matrix}\\[4pt]
 \text{before insertion}&\text{ordinary insertion}&\text{Proctor insertion}
 \end{array}
\]
The middle tableau has four entries in its first two columns, whereas for each $j=1,2,3$
Proctor's rule permits at most $j$ entries from $[j]=\{1,\ldots,j\}$ in these columns. Here the
bound fails at $j=3$, so we discard the displaced $3$ and erase the other $3$.
The last two insertions, both of \(1\), give
\[
       \begin{matrix}2&2\end{matrix}
       \ \xrightarrow{\ 1\ }\ 1\ \xrightarrow{\ 1\ }\ \varnothing.
\]
The first $1$ displaces a $2$, which cancels the other $2$, and the second cancels the first.

To obtain the height of the path, we apply $f$, which replaces a first column of length $c$ by
one of length $\min(c,3-c)$. The number of boxes left is the height of the path.
\begin{center}
\renewcommand{\arraystretch}{1.32}
\begin{tabular}{@{}lccccccc@{}}
\toprule
Letters still to insert & 6&5&4&3&2&1&0\\
\midrule
Shape & \(\varnothing\)&\((1)\)&\((1,1)\)&\((2,1)\)&\((2)\)&\((1)\)&\(\varnothing\)\\
Height & 0 & 1 & 1 & 2 & 2 & 1 & 0\\
\bottomrule
\end{tabular}
\end{center}
Read from right to left, starting when no letters remain, the heights are $0,1,2,2,1,1,0$, which
are the heights of the upper path. The path can also be read forwards. If we undo one insertion
at a time, starting with the empty tableau, the letters that come out are $112323$, the row word
of $T$ (Corollary~\ref{cor:read}).

The reversal property comes from a perfect matching attached to $T$. In our example, the
matching constructed in Section~\ref{sec:matching} is $\{14,26,35\}$, where $ab$ denotes an edge
joining $a$ to $b$.
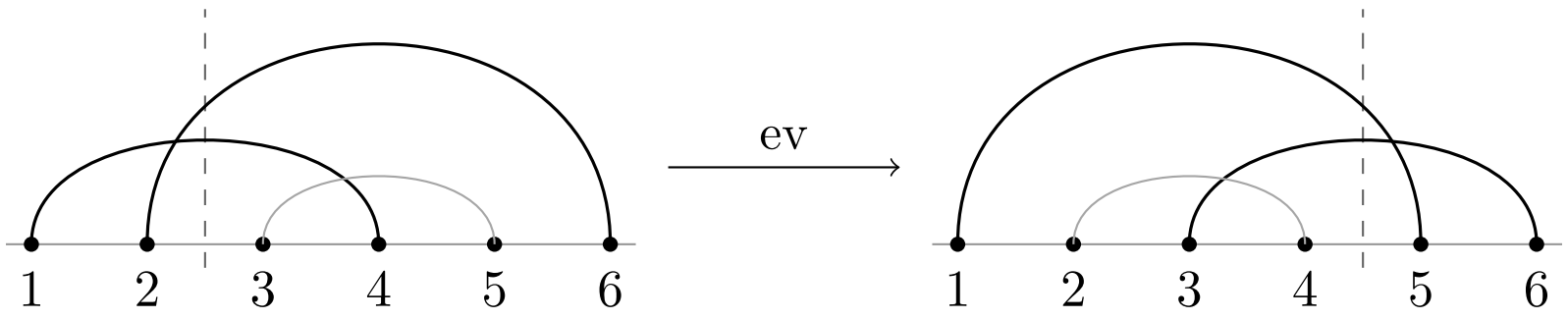
\begin{center}
\begin{tikzpicture}[x=.78cm,y=.72cm]
\foreach \offset/\cut/\l/\r/\h in {0/2.5/1/4/1.3,8/4.5/3/6/1.3}{
\begin{scope}[shift={(\offset,0)}]
\draw[black!40] (.78,0)--(6.22,0);
\draw[black!60,dashed] (\cut,-.22)--(\cut,2.2);
\draw[semithick] (\l,0) .. controls (\l,\h) and (\r,\h) .. (\r,0);
\foreach \i in {1,...,6} \fill (\i,0) circle (1.45pt) node[below=2pt] {\(\i\)};
\end{scope}}
\draw[semithick] (2,0) .. controls (2,2.5) and (6,2.5) .. (6,0);
\draw[black!35] (3,0) .. controls (3,.85) and (5,.85) .. (5,0);
\draw[semithick] (9,0) .. controls (9,2.5) and (13,2.5) .. (13,0);
\draw[black!35] (10,0) .. controls (10,.85) and (12,.85) .. (12,0);
\draw[->] (6.5,.72)--node[above]{\tablefont\(\ev\)}(8.5,.72);
\end{tikzpicture}
\end{center}
The edges \(14\) and \(26\) through the cut after \(2\) cross each other.
So do their reflections \(36\) and \(15\) through the cut after \(4\).
Both cuts give a row of length two. Had the two edges been nested,
they would have given a column of height two.

For tableaux with even rows, this reading gives the whole shape. Among the edges through a cut,
the largest family of pairwise crossing edges gives the length of the first row, the largest
union of two such families gives the size of the first two rows together, and so on. Reflection
preserves all these numbers. The link between reflection and evacuation is known for Sundaram's
oscillating tableaux, which are in bijection with perfect matchings \cite[Thm.~3.3]{prw}. Here
we identify the shapes of Proctor insertion with the transposes of the cut shapes of this
matching (Theorem~\ref{thm:E}).

\head{Organization} After relating oscillating $N$-orthogonal tableaux to vacillating tableaux
in Section~\ref{sec:paths}, we recall Proctor insertion and state Theorem~\ref{thm:A} in
Section~\ref{sec:preliminary}. Section~\ref{sec:spin} describes the insertion by two operations
on adjacent columns, and Section~\ref{sec:walks} characterizes the words whose Proctor insertion
tableau is empty. In Section~\ref{sec:open} we read a path forwards, which proves
Theorem~\ref{thm:B} and Okada's identities. Section~\ref{sec:matching} contains the proofs of
Theorems~\ref{thm:E}, \ref{thm:record} and~\ref{thm:A}, and Section~\ref{sec:rubey} the proof of
Rubey's conjecture. The combinatorial argument ends there. After a study of the two tableaux at
a cut in Section~\ref{sec:split}, we treat Watanabe's correspondence in
Section~\ref{sec:comparison}, the quantum symmetric pair in Section~\ref{sec:quantum} and the
reversal of invariant tensors in Section~\ref{sec:reversal}.

\section{Oscillating and vacillating tableaux}\label{sec:paths}

We determine how much of an oscillating $N$-orthogonal tableau $\Gamma$ is retained by
$f\Gamma$. In the example of the introduction the column of height two and the single box both
give height one. Throughout, we fix $N\ge2$ and put $k=\lfloor N/2\rfloor$. We write
$c_j=c_j(\mu)$ for the column lengths of a shape $\mu$ and call $c_1(\mu)=\ell(\mu)$ its height.
The height of the Riordan path is the size of $f\mu$.

\begin{definition}\label{def:paths}
Let \(\cO_N=\{\mu:c_1(\mu)+c_2(\mu)\le N\}\). For \(\mu\in\cO_N\) define
\begin{equation}\label{eq:sigmaf}
 \sigma\mu:\ c_1\mapsto N-c_1,\qquad f\mu:\ c_1\mapsto\min(c_1,N-c_1),
\end{equation}
the other columns being unchanged. An oscillating $N$-orthogonal tableau, or simply an
oscillating tableau, is a sequence $\Gamma=(\mu_0,\ldots,\mu_n)$ with $\mu_0=\varnothing$,
$\mu_t\in\Oh$ and $|\mu_t\UD\mu_{t-1}|=1$ for $1\le t\le n$. As for walks in Weyl chambers
\cite{grabinermagyar}, we also call it a path. We write $\Osc_n(\varnothing\to\mu)$ for the set
of oscillating tableaux with $\mu_n=\mu$. For any sequence $\Gamma$ of elements of $\Oh$, put
$\rev\Gamma=(\mu_n,\ldots,\mu_0)$, $\sigma\Gamma=(\sigma\mu_t)_{t=0}^n$ and
$f\Gamma=(f\mu_t)_{t=0}^n$. The sequences $\rev\Gamma$ and $\sigma\Gamma$ need not start at
$\varnothing$.
\end{definition}

Since $c_2\le\min(c_1,N-c_1)$, both maps preserve $\Oh$, and $\sigma^2=\id$. The partition
$\sigma\mu$ is the associate of $\mu$. The simple $\Oo_N$-modules of labels $\mu$ and
$\sigma\mu$ differ by the determinant \cite[\S2]{okada}, and $f\mu$ is the one with the shorter
first column, with equality when $\mu=\sigma\mu$. Oscillating $N$-orthogonal tableaux are
defined in \cite[\S2]{proctor}, and the only shapes with $f\mu=\varnothing$ are
$D_0=\varnothing$ and $D_1=D=(1^N)$.

In odd dimension a step between first columns of lengths $k$ and $k+1$ disappears under $f$. For
$N=2k+1$ with $k\ge1$, a vacillating tableau of length $n$ is a walk
$\varnothing=\lambda_0,\ldots,\lambda_n$ in the Weyl chamber of type $B_k$
\cite{jag18,sundaram90}. Its vertices are partitions with $\ell(\lambda_t)\le k$, and its steps
satisfy
\begin{equation}\label{eq:vac}
 \lambda_t-\lambda_{t-1}\in\{\pm\epsilon_1,\ldots,\pm\epsilon_k\}\cup\{0\},\qquad \lambda_t=\lambda_{t-1}\ \Longrightarrow\ \ell(\lambda_t)=k .
\end{equation}
This convention differs from \cite[Def.~1]{cddsy}. For $N=3$, the successive sizes
$(|\lambda_t|)_{t=0}^n$ of a vacillating tableau ending at $\varnothing$ are the heights of a
Riordan path.

\begin{figure}[!htbp]
\centering
\begin{tikzpicture}[x=0.92cm,y=0.51cm]
  \draw[orth guide] (-0.12,0) -- (4.14,0);
  \draw[orth guide,densely dashed] (-0.12,2) -- (4.14,2);
  \node[left,font=\scriptsize] at (-0.12,2) {$k=2$};
  \draw[orth path] (0,0) -- (1,1) -- (2,2) -- (3,3) -- (4,4);
  \draw[orth path,dashed] (2,2) -- (3,1) -- (4,0);
  \foreach \px/\py in {0/0,1/1,2/2,3/3,4/4,3/1,4/0} {
    \node[orth vertex] at (\px,\py) {};
  }
  \node[font=\tablefont,above right] at (4,4) {$(1^4)$};
  \node[font=\tablefont,above right] at (4,0) {$\varnothing$};
  \draw[orth arrow] (5.35,1.6) -- node[above] {$f$} (6.65,1.6);
  \draw[orth guide] (7.14,0) -- (11.42,0);
  \draw[orth guide,densely dashed] (7.14,2) -- (11.42,2);
  \draw[orth path] (7.28,0) -- (8.28,1) -- (9.28,2) -- (10.28,1) -- (11.28,0);
  \foreach \px/\py in {7.28/0,8.28/1,9.28/2,10.28/1,11.28/0} {
    \node[orth vertex] at (\px,\py) {};
  }
  \foreach \t in {0,...,4} {
    \node[font=\scriptsize,black!72,below] at (\t,0) {$\t$};
    \node[font=\scriptsize,black!72,below] at ({7.28+\t},0) {$\t$};
  }
\end{tikzpicture}
\caption{For \(N=4\) the column heights \(0,1,2,3,4\) and
\(0,1,2,1,0\) have the same image under \(f\).}
\label{fig:even-fold}
\end{figure}
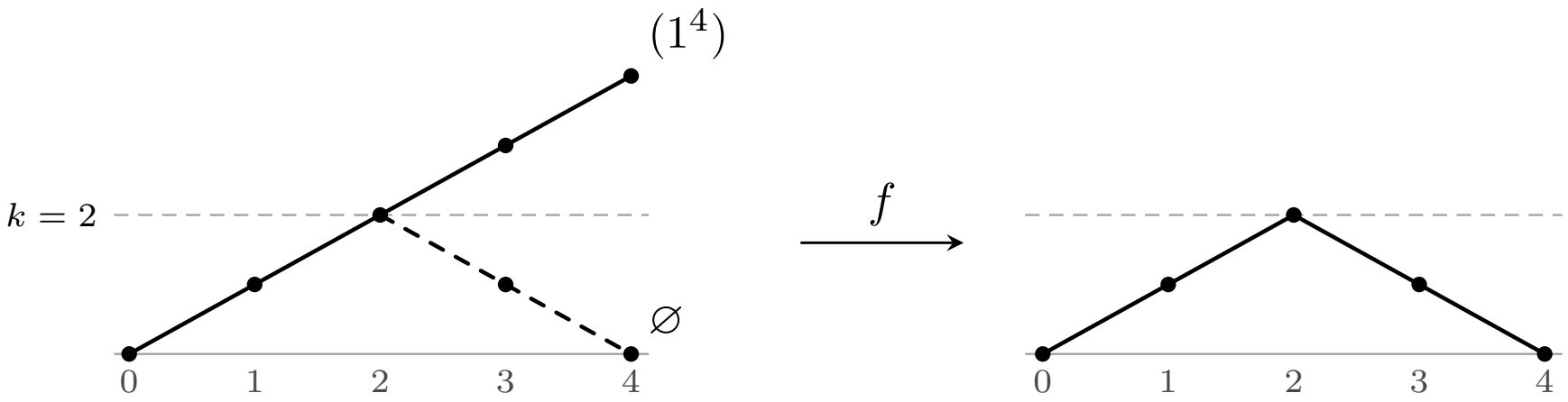

For $N=2k$, a shape $\lambda$ with $\ell(\lambda)\le k$ has the preimages $\lambda$ and
$\sigma\lambda$ under $f$, which coincide exactly when $\ell(\lambda)=k$. Hence, whenever the
height of $f\Gamma$ decreases from $k$, the sign of $c_1-k$ must be chosen
(Figure~\ref{fig:even-fold}). A departure from height $k$ is a step of $f\Gamma$ from height $k$
to $k-1$ (these steps are counted in \cite[Cor.~5.5(4)]{okada}). An excursion is a maximal
interval on which $f\Gamma$ has height $<k$, including intervals meeting either endpoint.

\begin{lemma}\label{lem:lifts}
\textup{(a)} $\sigma$ is an automorphism of the graph on $\Oh$ whose edges join the shapes that
differ by one box. It negates the change of $c_1$ along a first-column move and preserves all
other moves.

\textup{(b)} If $N=2k+1$, $\Gamma\mapsto f\Gamma$ is a bijection from oscillating $N$-orthogonal
tableaux onto vacillating tableaux, and
$f\mu_n=\varnothing\Longleftrightarrow\mu_n\in\{\varnothing,D\}$.

\textup{(c)} If $N=2k$, an oscillating tableau $\Gamma$ is determined by $f\Gamma$ and by the
sign of $c_1-k$ on each excursion. On the initial excursion $c_1<k$, and the signs on all
subsequent excursions can be chosen independently. In particular, an oscillating tableau $O$
from $\varnothing$ whose shapes have at most $k$ rows has exactly $2^{\ex(O)}$ lifts, where
$\ex(O)$ counts its departures from height $k$. Applying $\sigma$ changes all the signs.
\end{lemma}
\begin{proof}
(a) Under $\sigma$, $\Delta c_1\mapsto-\Delta c_1$, and $\Delta c_j\mapsto\Delta c_j$ for $j>1$.

(b) Only moves $k\leftrightarrow k+1$ become stationary steps under $f$. Conversely, for a
vacillating tableau $(\lambda_t)$ the lift is
\[
  \mu_t=\sigma^{e_t}\lambda_t,\qquad e_t=(t-|\lambda_t|)\bmod 2.
\]
Indeed, $e_t$ is constant across steps that add or remove a box, which lift by (a), and it
switches at stationary steps, which are allowed only at height $k$, where the two lifts differ
by one box. Uniqueness follows from $|\mu_t|\equiv t\pmod2$ and
$|\sigma\lambda|-|\lambda|=N-2c_1(\lambda)$ odd. In particular
$f^{-1}(\varnothing)=\{\varnothing,D\}$.

(c) Every walk from $\varnothing$ that adds or removes one box at each step and has height at
most $k$ is its own lift since $c_1+c_2\le2k$. At height $k$, $\sigma\mu=\mu$. Each departure
from height $k$ lifts to $k\to k\pm1$, fixing the sign of $c_1-k$ until the next visit to $k$ or
the end, since $|\Delta c_1|\le1$. By (a) one can reflect each such excursion independently, and
the initial sign is forced by $c_1(\mu_0)=0$, giving $2^{\ex(O)}$ lifts.
Figure~\ref{fig:even-fold} illustrates the choice at $t=3$ encoded by Watanabe's sign in
Section~\ref{sec:comparison}.
\end{proof}

\section{Proctor insertion}\label{sec:preliminary}

In ordinary row insertion \cite{schensted}, a letter displaces the first strictly larger entry
in its row. That entry is inserted into the next row, and so on until a letter can be appended.
Each insertion adds one box. The labels of the new boxes form the recording tableau $\Qord(w)$,
and the entries left at the end form $\Pord(w)$. In representation theory this describes the
decomposition of $(\mathbb C^N)^{\otimes n}$ under $\GL_N$ \cite{bumpschilling,kashiwara}. For
other classical groups, tensoring with the vector representation can also remove a box. Berele
gave such an insertion for $\mathrm{Sp}_{2n}$ \cite{berele86}, and Sundaram studied it and
constructed an analogue for $\SO(2n+1)$ \cite{sundaramthesis,sundaram90}. We use the orthogonal
insertion of Proctor \cite{proctor}, which applies in both even and odd dimensions. See also
\cite{fulmekkrattenthaler,lecouvey}. The reflection principle counts the resulting walks in Weyl
chambers \cite{gesselzeilberger,grabinermagyar}.

\head{Cancellation} Write $[N]=\{1,\ldots,N\}$ and $[0]=\varnothing$. We number rows from the
top, write $\sh P$ for the shape of $P$, and separate rows by a slash, so that our first tableau
is $12/35/46$. The semistandard tableaux of shape $\mu$ on $[N]$, whose rows increase weakly and
whose columns increase strictly, form $\SST_N(\mu)$. Reading each column from bottom to top,
taking the columns from left to right, gives the column word $\col(P)$. For the columns
$C_1,C_2,\ldots\subseteq[N]$ of a tableau $P$, with missing columns empty, set
\begin{equation}\label{eq:orth}
 d_P(z)=|C_1\cap[z]|+|C_2\cap[z]|-z\qquad(0\le z\le N),
\end{equation}
and define, following Proctor \cite{proctor}, the $N$-orthogonal tableaux by
\(\Orb_N(\mu)=\{P\in\SST_N(\mu):d_P(z)\le0\ \forall z\}\),
\(\Orb_N=\bigsqcup_{\mu\in\cO_N}\Orb_N(\mu)\).
Indeed, \(d_P(N)\le0\) forces \(\mu\in\cO_N\).

For instance, \(23/3\) is orthogonal for \(N=3\).
Ordinary insertion of \(2\) gives \(22/33\), for which the three
values \(d_P(1),d_P(2),d_P(3)\) are \(-1,0,1\). The following
rule stops the insertion as soon as the violation would occur.

\begin{definition}[Proctor's orthogonal insertion \cite{proctor}]\label{def:coarse}
For \(T\in\Orb_N\) and \(x\in[N]\), compute \(T\leftarrow_{\rm c}x\)
by ordinary row insertion with the following stopping rule.
If placing a carried letter \(r\) in column \(j\le2\) would make
\(d(r)>0\), discard the carried letter without placing it, delete
\(r\) from column \(3-j\), and slide the hole out by jeu de taquin,
choosing the lower entry on ties. Put
\(H(w)=(\cdots(\varnothing\leftarrow_{\rm c}w_1)\cdots)\leftarrow_{\rm c}w_n\)
and \(\Gamma(w)=(\sh H(w_{\le t}))_{t=0}^n\).
\end{definition}
\begin{theorem}[{\cite[Thm.~3]{proctor}}]\label{thm:proctor}
The map \(w\mapsto(H(w),\Gamma(w))\) is a bijection
\([N]^n\to\bigsqcup_\mu\Orb_N(\mu)\times\Osc_n(\varnothing\to\mu)\).
\end{theorem}

When the erased entry lies inside the diagram, one must follow
the hole. For instance, with \(N=4\), inserting \(1\) into \(13/4\)
would place a second \(1\) in the top row. The two \(1\)'s cancel,
and \(3\), the smaller neighbour, slides into the hole.
\[
 \begin{matrix}1&3\\4&\end{matrix}
 \ \xrightarrow{\ 1\ }\
 \begin{matrix}\square&3\\4&\end{matrix}
 \ \longrightarrow\ \begin{matrix}3\\4\end{matrix}.
\]
This cancellation and those of the introduction each remove one box, although only this one
requires a slide. We shall use two consequences of Theorem~\ref{thm:proctor} and of the
definitions. First, the tableau after a step and the shape before it determine the letter.
Second, the complement that acts on shapes also acts on tableaux. It enters Watanabe's
normalization \cite[\S\S2.4--2.5, Rem.~2.5.2]{tableaux}.

\begin{lemma}[One step back]\label{lem:back}
Let \(P'\in\Orb_N\), and let \(\mu\in\cO_N\) differ from \(\sh P'\) by
one box. There is exactly one pair \((P,x)\) with \(P\in\Orb_N(\mu)\),
\(x\in[N]\) and \(P\leftarrow_{\rm c}x=P'\).
\end{lemma}
\begin{proof}
Fix a path \(\Delta\) that builds \(\mu\) one box at a time.
Append the step from \(\mu\) to \(\sh P'\). By Theorem~\ref{thm:proctor}
the extended path and \(P'\) determine a unique word \(vx\).
Thus \((H(v),x)\) works. Conversely any solution supplies such a word
by applying the same theorem to \((P,\Delta)\).
\end{proof}

\begin{lemma}\label{lem:star}
Write \(P^*\) for the tableau obtained by replacing \(C_1\) by
\([N]\setminus C_1\). Then
\(P\in\Orb_N(\mu)\Rightarrow P^*\in\Orb_N(\sigma\mu)\) and \((P^*)^*=P\).
\end{lemma}
\begin{proof}
Put \(a_z=|C_1\cap[z]|\), \(b_z=|C_2\cap[z]|\).
The row inequalities between the first two columns and \(d_P(z)\le0\)
amount to \(b_z\le a_z\le z-b_z\) for all \(z\).
Complementation interchanges the bounds by \(a_z\mapsto z-a_z\),
fixes all other columns and squares to the identity.
\end{proof}

\head{Paths ending at $\varnothing$ or $D$} Although an oscillating tableau may remove boxes,
those that end at $\varnothing$ or at the full column $D$ are recorded by standard tableaux, and
the endpoint gives the common parity of the rows. Let $\SYT(\lambda)$ denote the standard Young
tableaux of shape $\lambda$, and write $\SYT(n)=\bigsqcup_{\lambda\vdash n}\SYT(\lambda)$. We
pad partitions by zeros. For $N\ge2$ and $\delta\in\{0,1\}$, set
\begin{equation}\label{eq:T}
 \cT_N^\delta(n)=\{T\in\SYT(\lambda):\lambda\vdash n,\ \ell(\lambda)\le N,\ \lambda_1\equiv\cdots\equiv\lambda_N\equiv\delta\pmod 2\}
\end{equation}
and put $\Tset(n)=\cT_N^0(n)\sqcup\cT_N^1(n)$. In particular, a tableau in the odd class has
exactly $N$ nonempty rows. For $N=2k+1$, there are as many vacillating tableaux of length $n$
ending at $\varnothing$ as there are elements of $\Tset(n)$ \cite[Cor.~5.5(3)]{okada},
\cite{jag18,jag19}. This is the empty-shape case of the bijection problem discussed by
Jagenteufel \cite{jag19}. For a general final shape one must also specify an orthogonal
Littlewood--Richardson tableau.

Write $u_i$ for the row containing $i$ in $T$. The word $u_1\cdots u_n$ is the lattice word of
$T$. Every prefix contains at least as many letters $i$ as letters $i+1$, and every such word
comes from exactly one standard tableau. On words, $\rev$ reverses the letters, and we use both
readings,
\[
 \rowword(T)=u_1\cdots u_n,\qquad w_T=\rev\rowword(T)=u_n\cdots u_1.
\]
For $T=12/35/46$, inserting $w_T=323211$ gave the upper path of Figure~\ref{fig:first} when we
read the shapes $f\mu$ backwards. To get that path in insertion order we start with $\ev T$, and
we shall see why in Sections~\ref{sec:walks} and~\ref{sec:matching}.

\begin{theorem}[Evacuation and reversal]\label{thm:A}
Let $N\ge2$ and $\delta\in\{0,1\}$. The map
\begin{equation}\label{eq:GN}
 G_N:\cT_N^\delta(n)\longrightarrow\Osc_n(\varnothing\to D_\delta),\qquad G_N(T)=\Gamma(\myw),
\end{equation}
is a bijection. Evacuation acts by
\[
 G_N(\ev T)=\sigma^\delta\rev G_N(T),\qquad fG_N(\ev T)=\rev fG_N(T).
\]
For odd $N$, $F_N=f\circ G_N$ is a bijection from $\Tset(n)$ onto the vacillating tableaux of
length $n$ ending at $\varnothing$. For even $N$, $G_N(T)$ is determined by $fG_N(T)$ and by the
sign of $c_1-k$ on each excursion after the first. Evacuation reverses the order of the
excursions and, when $\delta=1$, changes every sign, including that of the initial excursion
before reversal.
\end{theorem}

\begin{example}\label{ex:intro}
For \(N=3\), the second step distinguishes \(12/34\) from \(13/24\)
since $|f(2)|=2$ and $|f(1,1)|=1$.
\begin{center}
\tablefont
\begin{tabular}{@{}llll@{}}
\toprule
\(T\) & \(w_{\ev T}\) & \(G_3(T)\) & \(F_3(T)\)\\
\midrule
\(1234\) & \(1111\) & \(\varnothing,1,\varnothing,1,\varnothing\) & \((1,-1,1,-1)\)\\
\(12/34\) & \(2211\) & \(\varnothing,1,2,1,\varnothing\) & \((1,1,-1,-1)\)\\
\(13/24\) & \(2121\) & \(\varnothing,1,11,1,\varnothing\) & \((1,0,0,-1)\)\\
\(1/2/3\) & \(321\) & \(\varnothing,1,11,111\) & \((1,0,-1)\)\\
\bottomrule
\end{tabular}
\end{center}
Evacuation fixes these tableaux and reversal fixes the paths $F_3(T)$.
\end{example}

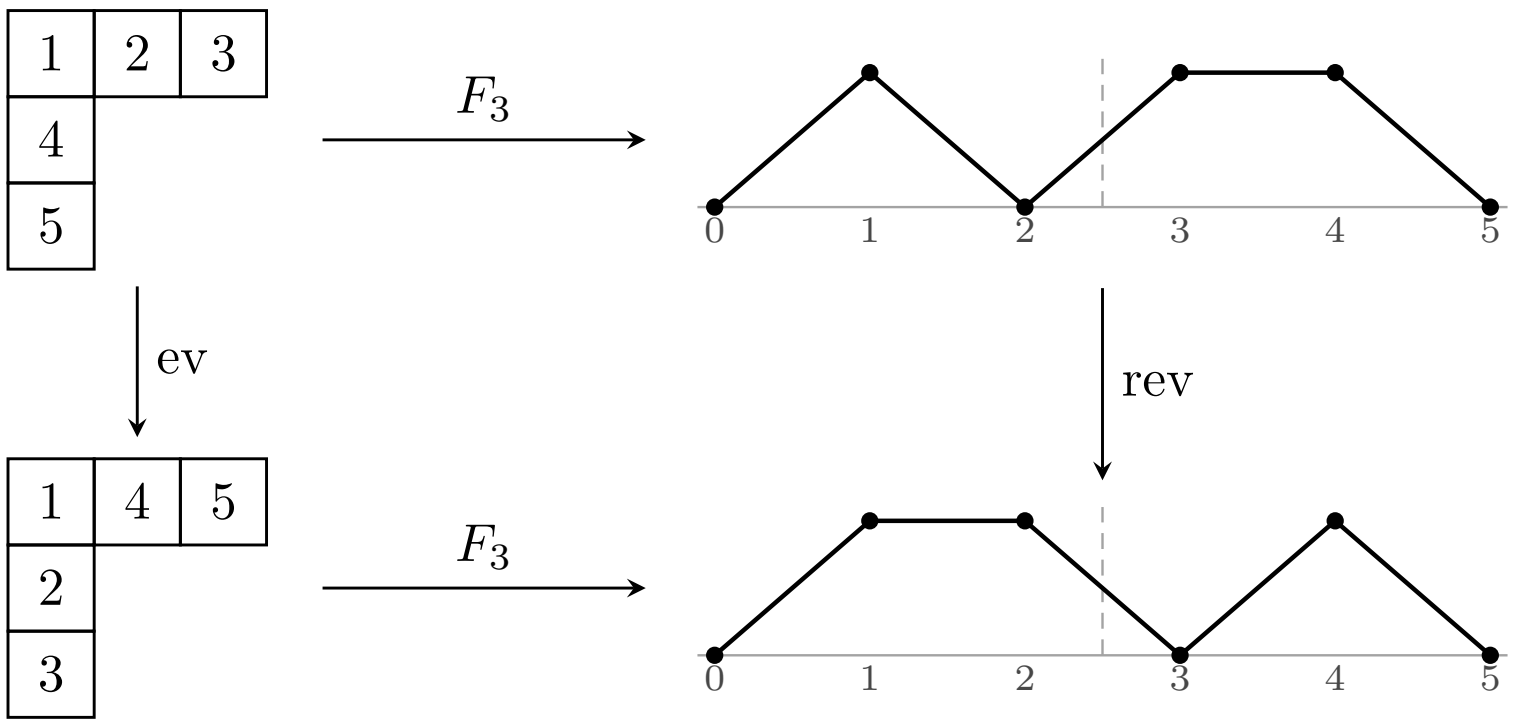
\begin{figure}[!htbp]
\centering
\begin{tikzpicture}[x=0.57cm,y=0.57cm]
  \OrthFigureCell{0}{5}{1}
  \OrthFigureCell{1}{5}{2}
  \OrthFigureCell{2}{5}{3}
  \OrthFigureCell{0}{4}{4}
  \OrthFigureCell{0}{3}{5}
  \OrthFigureCell{0}{-0.2}{1}
  \OrthFigureCell{1}{-0.2}{4}
  \OrthFigureCell{2}{-0.2}{5}
  \OrthFigureCell{0}{-1.2}{2}
  \OrthFigureCell{0}{-2.2}{3}
  \draw[orth arrow] (3.65,4.5) -- node[above] {$F_3$} (7.4,4.5);
  \draw[orth arrow] (3.65,-0.7) -- node[above] {$F_3$} (7.4,-0.7);
  \draw[orth arrow] (1.5,2.8) -- node[right] {$\ev$} (1.5,1.05);
  \foreach \base in {3.72,-1.48} {
    \draw[orth guide] (8,{\base}) -- (17.4,{\base});
    \draw[orth guide,densely dashed] (12.7,{\base}) -- (12.7,{\base+1.72});
    \foreach \t in {0,...,5} {
      \node[font=\scriptsize,black!72,below,inner sep=1.8pt]
        at ({8.2+1.8*\t},{\base}) {$\t$};
    }
  }
  \draw[orth path] (8.2,3.72) -- (10,5.28) -- (11.8,3.72) --
    (13.6,5.28) -- (15.4,5.28) -- (17.2,3.72);
  \draw[orth path] (8.2,-1.48) -- (10,0.08) -- (11.8,0.08) --
    (13.6,-1.48) -- (15.4,0.08) -- (17.2,-1.48);
  \foreach \px/\py in {8.2/3.72,10/5.28,11.8/3.72,13.6/5.28,15.4/5.28,17.2/3.72,
                       8.2/-1.48,10/0.08,11.8/0.08,13.6/-1.48,15.4/0.08,17.2/-1.48} {
    \node[orth vertex] at (\px,\py) {};
  }
  \draw[orth arrow] (12.7,2.78) -- node[right] {$\rev$} (12.7,0.55);
\end{tikzpicture}
\caption{Evacuation on the two tableaux of shape \((3,1,1)\) shown
here exchanges their Riordan paths. The dashed line marks the axis
of reflection \(t=5/2\).}
\label{fig:evacuation-rank-three}
\end{figure}

Figure~\ref{fig:evacuation-rank-three} shows why the complement is needed for odd rows. Both
oscillating tableaux $G_3(T)$ end at $(1^3)$, and reversing the order alone would start the new
path there. Starting at the full column complements every shape, by \eqref{eq:covariance} and
the proof of Theorem~\ref{thm:A} in Section~\ref{sec:matching}.

\section{Insertion by column moves}\label{sec:spin}

In this section we describe Proctor insertion by two operations on adjacent columns. Both the
bumps of ordinary insertion and the slides that follow a cancellation move a letter from a
column to the column on its left, and the same criterion decides which letter moves. Take a list
$M=(C_1,C_2,\ldots)$ of subsets of $[N]$, padded on the right by empty columns, and read each
set in decreasing order in $\col M$. For two neighbouring columns $A,B$, put
\[
 e_z(A,B)=|B\cap[z]|-|A\cap[z]|\qquad(0\le z\le N).
\]
The columns $A$ and $B$ form a semistandard tableau if and only if $e_z(A,B)\le0$ for all $z$,
and the condition $d_M\le0$ of \eqref{eq:orth} is the same condition for $[N]\setminus C_1$ and
$C_2$, since $d_M(z)=e_z([N]\setminus C_1,C_2)$.
As in the signature rule for crystal operators \cite{bumpschilling}, write a minus for each
letter of $B\setminus A$ and a plus for each letter of $A\setminus B$, in increasing order, and
cancel adjacent pairs $+-$. The remaining minuses are the letters at which $e_z(A,B)$ reaches a
new positive maximum, and we call them the unpaired letters of $B$. If there is an unpaired
letter, move the last one from $B$ to $A$.
\begin{itemize}
\item On $C_j,C_{j+1}$ this transfers a letter to the left.
\item On $[N]\setminus C_1,C_2$ it cancels both copies of a letter in $C_1,C_2$, as in Proctor insertion.
\end{itemize}
For $22/33$ we have $e_z(C_1,C_2)=0$ for all $z$, whereas $d_M(1),d_M(2),d_M(3)$ are $-1,0,1$,
so the two $3$'s cancel, as in the introduction. The order in which the moves are applied does
not matter.

\begin{lemma}\label{lem:rect}
Transfers alone end at $\Pord(\col M)$. With both moves the result does not depend on the order
of the moves. Denote it by $H(M)$. It is an $N$-orthogonal tableau, and, regarding a tableau as
the list of its columns,
\[
 H(M)=H(\Pord(\col M)),\qquad H(M^*)=H(M)^*,
\]
where $*$ complements the first column.
\end{lemma}
\begin{proof}
The unpaired letters determine the first column of $\Pord(\col(A)\,v)$.
Let \(B\) be the first column of \(P_{\RS}(v)\). On restricting to
\([z]\), the length of the new first column is
\begin{equation}\label{eq:firstcol}
 \max_{0\le y\le z}\bigl(|A\cap(y,z]|+|B\cap[y]|\bigr)
       =|A\cap[z]|+\max_{0\le y\le z}e_y(A,B).
\end{equation}
Indeed, restriction commutes with insertion since larger letters
cannot bump smaller ones. A strictly decreasing subsequence takes
letters above some cut \(y\) from \(A\), then letters at most \(y\)
from \(v\). For each cut we can take all of \(A\cap(y,z]\) and a
longest such subsequence of \(v\) \cite[Part~II]{schensted}.
Thus the first column consists of \(A\) and all the unpaired letters.

Now take \(v=\col B\). A transfer erases just the last unpaired letter, since
it lowers the difference of the counts by two from that letter on. The first column
is unchanged. Two decreasing blocks give at most two columns, so
the content determines the second. Knuth equivalence now shows
that a transfer preserves insertion in any surrounding word
\cite[Ch.~2]{fulton}. Exhausting the transfers gives a tableau,
necessarily \(P_{\RS}(\col M)\).

Two transfers can thus be continued to a common list. The same
holds for a cancellation and a transfer farther right, since complementing
\(C_1\) turns both into transfers. A cancellation and a transfer on the
first pair commute outright. One preserves the differences of the
two counts on every \([z]\), the other their sums.

Every move decreases \(\sum_j j|C_j|\), so induction gives uniqueness.
The stopping conditions give orthogonality, and \(*\) permutes the moves.
\end{proof}

In the case of a single insertion, the cancellation can be read off from the finished ordinary
tableau, and for a word this gives $H(w)=H(\Pord(w))$ (Proposition~\ref{prop:hi}).
For \(13/4\leftarrow_{\rm c}1\), start at the upper left just as
the incoming \(1\) joins the second column. Both horizontal arrows
move the same \(3\).
\begin{center}
\begin{tikzpicture}[x=1cm,y=1cm]
 \node (M) at (0,0) {\(\{1,4\}\mid\{1,3\}\)};
 \node (T) at (6.4,0) {\(\{1,3,4\}\mid\{1\}\)};
 \node (L) at (0,-1.28) {\(\{4\}\mid\{3\}\)};
 \node (H) at (6.4,-1.28) {\(\{3,4\}\mid\varnothing\)};
 \draw[orth arrow] (M) -- node[above,font=\tablefont]{move \(3\) left} (T);
 \draw[orth arrow] (L) -- node[above,font=\tablefont]{slide \(3\) left} (H);
 \draw[orth arrow] (M) -- node[left,font=\tablefont]{cancel both \(1\)'s} (L);
 \draw[orth arrow] (T) -- node[right,font=\tablefont]{cancel both \(1\)'s} (H);
\end{tikzpicture}
\end{center}

\begin{proposition}\label{prop:hi}\label{lem:spinH}
Let \(S=T\leftarrow x\) for \(T\in\Orb_N\) and \(x\in[N]\).
If \(S\) is orthogonal, then \(T\leftarrow_{\rm c}x=S\).
Otherwise take the least \(r\) with \(d_S(r)>0\). Delete \(r\)
from both of the first two columns of \(S\) and rectify by transfers.
The result is \(T\leftarrow_{\rm c}x\), of height one less than \(S\).

For every word \(w\),
\[
 H(w)=H(\{w_1\},\ldots,\{w_n\})
     =H(P_{\RS}(w)).
\]
Complementation commutes with each insertion,
\begin{equation}\label{eq:covariance}
 (T\leftarrow_{\rm c}x)^*=T^*\leftarrow_{\rm c}x .
\end{equation}
\end{proposition}
\begin{proof}
When \(A,B\) form a semistandard tableau, adding a letter to \(B\) or removing one from
\(A\) makes the difference of the counts at most one. The only possible transfer
moves \(B_h\) at the first row \(h\) with \(B_h<A_h\), counting a
missing entry as \(+\infty\). Indeed, \(e_z>0\) exactly when
\(B_i\le z<A_i\) for some \(i\).
Consider first a bump, which travels from right to left.
Start with \(x\) in a spare column on the right. Keep the carried
letter in the column \(B\) currently being tested, in its sorted
position \(i\). If \(A_i\le B_i\), the letter lands in \(B\) and
the next entry of this enlarged column is bumped, if present.
The set \(B\) stays the same. If \(B_i<A_i\), the letter passes
to the left by the transfer just described. It enters \(A\) in
the same row, since \(A_{i-1}\le B_{i-1}<B_i\) when \(i>1\).
Once in column one it stays there. Thus ordinary insertion crosses
each boundary at most once.
A slide travels from left to right.
With a hole in \(A\) at row \(i\), the compacted column has the
lower neighbour at \(A_i\). The right neighbour is \(B_i\).
Ties slide down, so the hole descends without changing the sets
until it exits or the same test \(B_h<A_h\) moves \(B_h\) left.
In the latter case the hole continues in \(B\).

It remains to compare the two procedures.
Without a cancellation \(S\) is orthogonal. Suppose Proctor stops
at \(r\). The current list \(M\) includes
the carried \(r\) in its landing column and a second \(r\) in the
other column \cite[Lemmas~6.1--6.2]{proctor}. To finish ordinary
insertion at most one transfer remains, between these two columns.
Hence \(d_M=d_S\). We have \(d_S(r)=1\), and \(d_S(z)\le1\) for
every \(z\), since on \([z]\) ordinary insertion adds at most one
box to \(T|_{[z]}\). Below \(r\) the ordinary and Proctor results
agree, since all subsequent bumps and slides involve letters at
least \(r\). Thus \(r\) is the only unpaired letter for a cancellation.

Deleting the pair from \(M\) leaves precisely Proctor's hole.
If it is in column one, its first possible horizontal slide is
the very transfer that finishes ordinary insertion, since deleting
the pair preserves all \(e_z(C_1,C_2)\). If the hole is in column
two, ordinary insertion has already reached column one.
Thus we can finish ordinary insertion first and delete the pair
from \(S\). Any remaining slides start in column two or farther
right. Column one has lost just \(r\), proving the height assertion.

We have obtained Proctor's tableau by legal moves. Apply
Lemma~\ref{lem:rect} at each prefix, using a spare column for the
next letter. Choose it beyond column one even when \(T\) is empty.
Then adjoining the letter commutes with \(*\), giving
\eqref{eq:covariance}.
\end{proof}

\section{Reversed row words and completions}\label{sec:walks}

We compute what a reversed row word $w_T$ leaves under ordinary and under Proctor insertion, and
characterize the words that leave the empty tableau or a full column. For instance, $323211$
leaves the empty tableau and $321$ leaves a full column.

\head{Insertion of reversed row words}
For \(T=12/35/46\), the word \(w_T=323211\) gives
\[
 \begin{array}{c@{\qquad\qquad}c@{\qquad\qquad}c}
    P_{\RS}&Q_{\RS}&H\\[2pt]
    \begin{matrix}1&1\\2&2\\3&3\end{matrix}&
    \begin{matrix}1&3\\2&4\\5&6\end{matrix}&\varnothing
 \end{array}
\]
For a fixed shape, only the middle tableau depends on the labelling.
Write \(Y_\lambda\) for the tableau of shape \(\lambda\) with row
\(i\) filled with \(i\), and \(C_\lambda\) for the column of indices
\(i\) for which \(\lambda_i\) is odd. For every \(T\in\SYT(\lambda)\) with \(\ell(\lambda)\le N\),
\begin{equation}\label{eq:RSrow}
      P_{\RS}(w_T)=Y_\lambda,\qquad
      Q_{\RS}(w_T)=\ev T,\qquad H(w_T)=C_\lambda .
\end{equation}

Indeed, in \(w_T\) each row gives a constant subsequence and
each column a strictly decreasing one. The first \(j\) rows
attain the bound \(\sum_h\min(j,c_h(\lambda))\) for a union of
\(j\) weakly increasing subsequences. By Greene's theorem
\cite{greene} the insertion shape is \(\lambda\). The content
is also \(\lambda\), forcing \(Y_\lambda\).

The same calculation on the last \(t\) letters gives the shape
of \(T|_{[t]}\). These are precisely the shapes that record
evacuation. In fact for any word \(w\) of length \(n\),
\begin{equation}\label{eq:suffix}
   \sh P_{\RS}(w_{>n-t})
       =\sh\bigl((\ev Q_{\RS}(w))|_{[t]}\bigr).
\end{equation}
Reversing the word and replacing each letter \(a\) by \(N+1-a\)
takes suffixes to prefixes, preserves insertion shape and evacuates
the recording tableau \cite[Thm.~A1.2.10]{stanley}. For repeated
letters, standardize equal letters from left to right. Reversal
and complementation together preserve this convention.

For the last identity, Proposition~\ref{prop:hi} lets us replace \(w_T\) by \(\col(Y_\lambda)\).
A column of $Y_\lambda$ acts on any column $C$ by symmetric difference,
\[
              H(C,[h])=C\mathbin{\triangle}[h].
\]
The unpaired letters are $[h]\setminus C$ for the transfers and $[h]\cap C$ for the
cancellations. The two moves commute and exhaust the right column. Since each $i$ changes
membership $\lambda_i$ times, we are left with $C_\lambda$.

\head{The least starting shape}
Read $w$ backwards, adding a box in row $i$ on reading $i$. We determine the partitions from
which this walk can start, stay in the Young lattice and finish with even rows. Each gap between
consecutive rows has to stay nonnegative and finish even. The bottom row only has to finish
even.
Fix a gap \(i<N\). A letter \(i\) gives an up-step, \(i+1\) a
down-step. Ignore the other letters. For \(i=1\) and \(w=31\)
the only step is up, so any odd starting height works.
In the \emph{original} order cancel adjacent pairs \((i+1,i)\)
in this subword. Read backwards, these are harmless up-down
pairs. The remainder \(i^{\varphi_i}(i+1)^{\varepsilon_i}\)
takes us down \(\varepsilon_i\) steps and up \(\varphi_i\).
The allowed heights are exactly
\begin{equation}\label{eq:walk}
     b=\deg_i(w)+2r,\quad r\ge0,\qquad
     \deg_i(w)=\varepsilon_i(w)+(\varphi_i(w)\bmod 2).
\end{equation}
We can compute this minimum \(d\) by reading \emph{forwards}
from zero. Appending \(i\) or \(i+1\) puts a step first in the
backwards walk, so \(b+1\) or \(b-1\) must be an old allowed height.
Thus
\begin{equation}\label{eq:foldwalk}
        i\colon d\longmapsto |d-1|,\qquad
        i+1\colon d\longmapsto d+1 .
\end{equation}

Let \(m_i(w)\) count the letters \(i\). Define the partition
\(\partial w\) by taking the least bottom row and the least gaps,
\begin{equation}\label{eq:boundary}
 (\partial w)_N=m_N(w)\bmod2,\qquad
 (\partial w)_i-(\partial w)_{i+1}=\deg_i(w)\quad (i<N).
\end{equation}
The choices are independent. Increasing any of them by an even
number gives all possible starting shapes \(\partial w+2\nu\),
where \(\nu\) ranges over partitions with at most \(N\) parts.
For a tableau we use its column word.

\begin{lemma}\label{lem:walk}
Proctor insertion preserves \(\partial w\), hence all the degrees
and all the letter parities.
\end{lemma}
\begin{proof}
Transfers preserve the reduced two-letter words by Knuth equivalence
\cite[\S2.2]{tableaux}. A cancellation is a transfer conjugated by
first-column complementation. In the backwards walk that column
comes last. Complementing it interchanges an up-down pair and
no steps, or a final up-step and a final down-step. Either final
step succeeds precisely at an odd incoming height. Thus degrees
are preserved. Transfers preserve content and cancellations remove
equal pairs. Now use Proposition~\ref{prop:hi} and note that
\((\partial w)_i\equiv m_i(w)\pmod2\) by the even ending condition.
\end{proof}

\begin{lemma}[Reversed lattice words]\label{lem:terminal}
For \(\delta=0,1\),
\[
 H(w)=D_\delta\quad\Longleftrightarrow\quad
 w=w_T\ \text{ for some }T\in\cT_N^\delta(|w|).
\]
\end{lemma}
\begin{proof}
Both terminal tableaux have all degrees zero. Thus if \(H(w)\)
is one of them we may start every gap at zero, so reading \(w\)
backwards builds a standard tableau. Now \eqref{eq:RSrow} gives
the row parities and the converse.
\end{proof}

\head{Completions} The words $21,31,32$ trace the same path $\varnothing,(1),(1,1)$, which can
return in two steps. The words, however, need endings of different lengths. We call a word $z$ a
completion of $w$ if $H(wz)=\varnothing$. Here are shortest completions for $N=3$.
\[
 \begin{array}{c@{\qquad}ccc}
  w&21&31&32\\
  \midrule
  H(w)&1/2&1/3&2/3\\
  \text{letters appended}&21&322111&3211
 \end{array}
\]
For \(31\) both gaps are one and the last row starts odd.
Thus \(\partial w=(3,2,1)\), explaining the six letters.

\begin{proposition}[Completion]\label{prop:complete}
We have \(H(wz)=\varnothing\) exactly when \(z=w_Q\) for some
\(Q\in\SYT(\partial w+2\nu)\), where \(\ell(\nu)\le N\).
In particular every word has a completion.
\end{proposition}
\begin{proof}
By Lemma~\ref{lem:terminal}, $H(wz)=\varnothing$ if and only if reading $wz$ backwards builds a
standard tableau with even rows. Reading $z$ backwards must first build a standard tableau $Q$.
The remaining letters succeed precisely when $\sh Q$ is an allowed starting shape for $w$, that
is, $\partial w+2\nu$.
\end{proof}

\section{Oscillating tableaux with arbitrary endpoint}\label{sec:open}

A word with a prescribed Proctor insertion tableau is not unique in general. Once we prescribe
the intermediate shapes as well, we can undo every insertion. We do this starting at the empty
tableau and moving forwards along the path. Let $\Gamma=(\mu_0,\ldots,\mu_n)$ and put
$P_0=\varnothing$. At step $t$, Lemma~\ref{lem:back} gives a unique tableau $P_t$ and letter
$u_t$ with
\begin{equation}\label{eq:QP}
 \sh P_t=\mu_t,\qquad P_t\ins u_t=P_{t-1}.
\end{equation}
We put the label $t$ at the end of row $u_t$ and write $Q(\Gamma)$ for the resulting array. For
the upper path of Figure~\ref{fig:first}, before applying $f$, the two readings are
\[
 \begin{array}{r@{\quad}ccc|ccc}
   \text{letters inserted}&3&3&2&1&2&1\\
   \text{letters ejected}&1&1&2&3&2&3 .
 \end{array}
\]
The first three outputs give $12/3$, the ordinary recording tableau of $332$. We explain the
agreement in Theorem~\ref{thm:record}, but first show directly that the array is standard and
determine its possible shapes.

\head{The image of the reading}
Put \(P=P_n\) and \(\mu=\sh P\). The decisive observation is
\[
                    H\bigl(\col(P)\,u_n\cdots u_1\bigr)=\varnothing.
\]
Indeed \(H(\col P)=P\) by Proposition~\ref{prop:hi}, and the rest
is \eqref{eq:QP} read backwards. Thus the ejected letters in
reverse order are a completion of \(P\).
For a partition \(\lambda\) with at most \(N\) rows, let
\(\mathcal P_N(\lambda,\mu)\) be the set of \(P\in\Orb_N(\mu)\)
such that \(\lambda=\partial P+2\nu\) for a partition \(\nu\).
Equivalently,
\begin{equation}\label{eq:branching}
   \varepsilon_i(P)\le\lambda_i-\lambda_{i+1}\quad(i<N),
   \qquad \lambda_i\equiv m_i(P)\pmod2\quad(i\le N).
\end{equation}
The inequalities keep the rows in order. The congruences make
the final row lengths even.

\begin{theorem}[Branching]\label{thm:B}
The forward reading gives a bijection
\begin{equation}\label{eq:openbij}
 \Osc_n(\varnothing\to\mu)\longrightarrow
 \bigsqcup_{\lambda\vdash n,\ \ell(\lambda)\le N}
 \SYT(\lambda)\times\mathcal P_N(\lambda,\mu),
 \qquad \Gamma\longmapsto(Q,P)=(Q(\Gamma),P_n).
\end{equation}
Its inverse inserts \(w_Q\) into \(P\) and reads the shapes backwards.
\end{theorem}
\begin{proof}
Proposition~\ref{prop:complete} says precisely that the completions
are the words \(w_Q\) in \eqref{eq:openbij}. Each gives a path by
the stated inverse, and \eqref{eq:QP} recovers all its letters.
\end{proof}

\head{Paths ending at a column} When $\mu$ is a column, Theorem~\ref{thm:B} takes a particularly simple form.
Write \(\Gamma_P(w)\) for the sequence of shapes obtained by
inserting \(w\) into \(P\), including its initial shape.
In the following corollary the path is obtained by inserting $w_T$ into the column $C_\lambda$
and reading the shapes backwards. For even rows this initial tableau is empty, while for odd
rows it is the full column, so that \eqref{eq:covariance} simply complements every shape. This
accounts for the two cases of Theorem~\ref{thm:A} before we address evacuation.

\begin{corollary}[Paths ending at a column]\label{cor:read}
Every standard tableau \(T\) of shape \(\lambda\) with at most
\(N\) rows is the forward reading of exactly one oscillating tableau ending
at a column, possibly empty. This path is
\(\rev\Gamma_{C_\lambda}(w_T)\). Its endpoint has height equal to
the number of odd rows of \(T\).
\end{corollary}
\begin{proof}
In a column the parities in \eqref{eq:branching} force \(P=C_\lambda\).
This column works. Reading \(\col(C_\lambda)\) backwards adds one box
to each odd row of \(\lambda\), from top to bottom. The row lengths
stay in order and end even.
\end{proof}

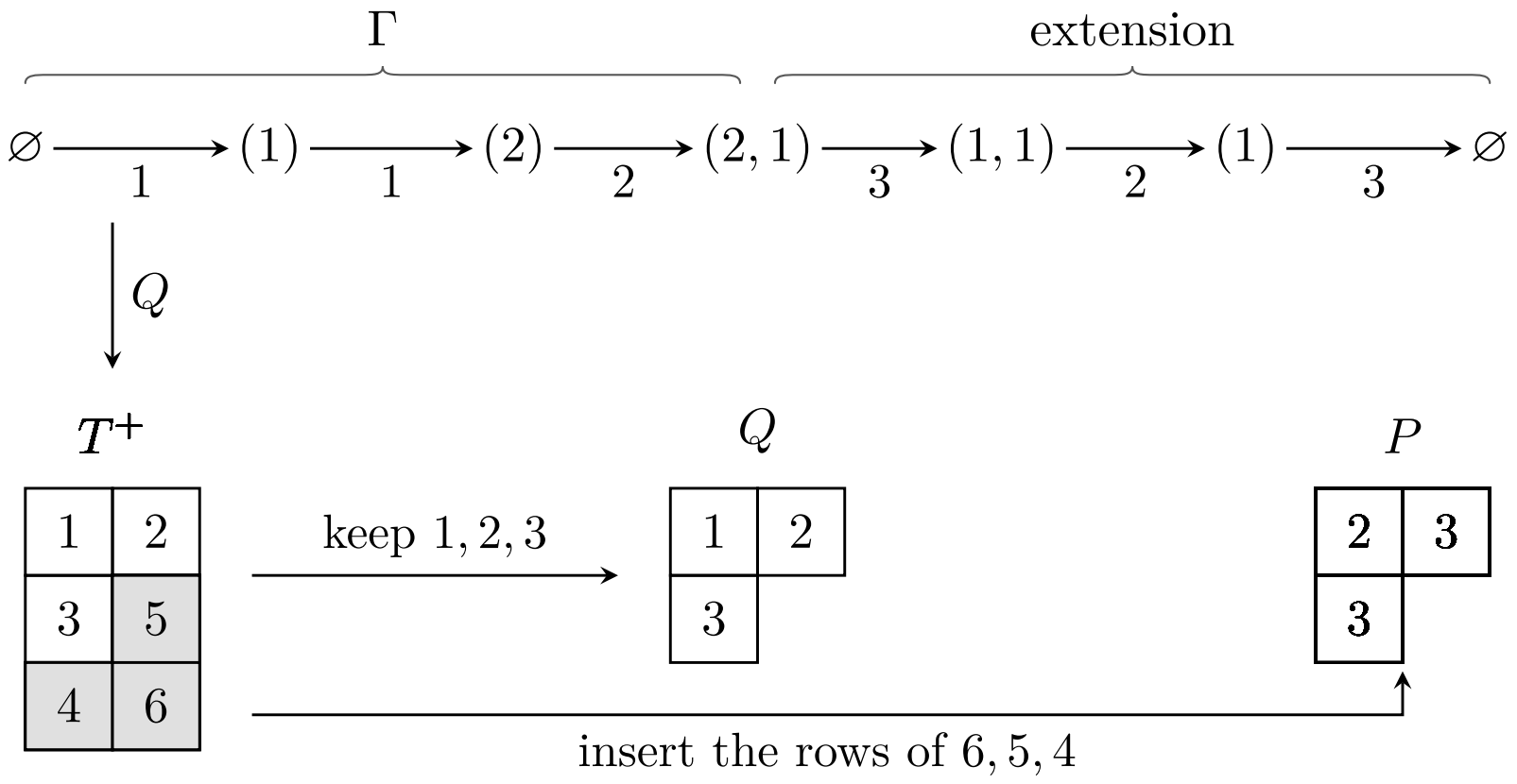
\begin{figure}[!htbp]
\centering
\begin{tikzpicture}[x=.61cm,y=.61cm]
 \foreach \px/\txt/\nm in {0/{\varnothing}/a,2.8/{(1)}/b,5.6/{(2)}/c,
    8.4/{(2,1)}/d,11.2/{(1,1)}/e,14/{(1)}/f,16.8/{\varnothing}/g}
    {\node[inner sep=1.5pt] (\nm) at (\px,6.9) {$\txt$};}
 \foreach \a/\b/\u in {a/b/1,b/c/1,c/d/2,d/e/3,e/f/2,f/g/3}
    \draw[orth arrow] (\a) -- node[below,font=\tablefont] {$\u$} (\b);
 \OrthBrace{0}{8.2}{\Gamma}
 \OrthBrace{8.6}{8.2}{\text{extension}}
 \foreach \x/\y/\n in {0/2/1,1/2/2,0/1/3,7.4/2/1,8.4/2/2,7.4/1/3}
     \OrthFigureCell{\x}{\y}{\n}
 \foreach \x/\y/\n in {1/1/5,0/0/4,1/0/6}
     \OrthFigureCell[fill=black!12]{\x}{\y}{\n}
 \foreach \x/\y/\n in {14.8/2/2,15.8/2/3,14.8/1/3}
     \OrthFigureCell{\x}{\y}{\n}
 \node[above] at (1,3.2) {$T^+$};
 \node[above] at (8.4,3.2) {$Q$};
 \node[above] at (15.8,3.2) {$P$};
 \draw[orth arrow] (1,6.05) -- node[right] {$Q$} (1,4.37);
 \draw[orth arrow] (2.6,2) -- node[above,font=\tablefont] {keep \(1,2,3\)} (6.8,2);
 \draw[orth arrow] (2.6,.4) -- node[below,font=\tablefont] {insert the rows of \(6,5,4\)} (15.8,.4) -- (15.8,.9);
\end{tikzpicture}
\caption{The letters below the arrows are the rows of the labels
of \(T^+\). Read the last three backwards to recover \(P\).}
\label{fig:open-closure}
\end{figure}

\head{Extension to the empty shape} Stop the upper path of Figure~\ref{fig:first} at its
midpoint, before applying $f$. Its last shape is $(2,1)$. To extend it to $\varnothing$, we can
remove the rightmost box first or the bottom box first, and both choices give the same pair of
tableaux. In Figure~\ref{fig:open-closure} the shaded labels give $323$. If we remove the bottom
box first, we get $12/34/56$ in place of $12/35/46$, and the shaded labels now give $332$. Both
words insert to $23/3$, and in both cases the first three labels give $12/3$.

In general, extend $\Gamma$ to $\varnothing$ by removing the boxes of $\mu$ in any order that
leaves a partition at each step, and let $T^+$ be the tableau of the extended path. Reading
forwards gives $Q=T^+|_{[n]}$ before it reaches the added steps. Read these steps backwards. By
\eqref{eq:QP}, inserting the row indices of the erased labels, largest label first, builds $P$
from the empty tableau, and since every step adds a box, this is ordinary insertion. The removal
order therefore affects neither $Q$ nor $P$. Jagenteufel uses a prescribed order in odd
dimension \cite[Def.~5.2, Thm.~5.3]{jag19}.

\head{Okada's enumeration} Okada asked for bijective proofs of the identities in
\cite[Cor.~5.5]{okada}. Krattenthaler treated the single row in part~(1) by growth diagrams
\cite[Thm.~3]{krattenthaler}, and Corollary~\ref{cor:read} gives part~(2).
For the remaining two we apply $f$. For $N=2k+1$, a vacillating tableau of length $n$ ending at
$(1^m)$, $0\le m\le k$, lifts uniquely by Lemma~\ref{lem:lifts}(b). Of $m,N-m$, the one
congruent to $n$ modulo two is the height of the endpoint of the lift, hence the number of odd
rows. This gives part~(3). In even dimension each departure from height $k$ gives a choice, and
this accounts for the weight in part~(4).

\begin{corollary}[{\cite[Cor.~5.5(4)]{okada}}]\label{cor:okada}
Let \(N=2k\), \(0\le m\le k\), and write \(o(Q)\) for the number of
odd rows of \(Q\). Then
\begin{equation}\label{eq:okada}
 \sum_{O\colon\varnothing\to(1^m),\ |O|=n} 2^{\ex(O)}
 =\#\{Q\in\SYT(n):\ell(\sh Q)\le 2k,\ o(Q)\in\{m,2k-m\}\},
\end{equation}
where $O$ ranges over the oscillating tableaux whose shapes have at most $k$ rows, and $\ex(O)$
counts their departures from height $k$.
\end{corollary}
\begin{proof}
Choose the sign of $c_1-k$ at each departure from height $k$. By Lemma~\ref{lem:lifts}(c) this
gives each lift once. Its final column has height $m$ or $2k-m$, which coincide for $m=k$. Apply
Corollary~\ref{cor:read}.
\end{proof}

\section{Perfect matchings and evacuation}\label{sec:matching}

We start with the oscillating tableaux that end at $\varnothing$. For $T\in\cT_N^0(n)$ with row word $u_1\cdots u_n$,
Corollary~\ref{cor:read} gives the shapes
\begin{equation}\label{eq:labels}
 \mu_t(T)=\sh H(u_n\cdots u_{t+1}),\qquad
 \mu(T)=\rev\Gamma(w_T)=\rev G_N(\ev T).
\end{equation}
We now show that these shapes reverse under evacuation.

\begin{example}\label{ex:six}
Return to \(T=12/35/46\) and \(\ev T=13/24/56\). Before folding we get
\[
\begin{array}{c@{\quad}ccccccc}
 t&0&1&2&3&4&5&6\\
 \midrule
 \mu_t(T)&\varnothing&1&2&21&11&1&\varnothing\\
 \mu_t(\ev T)&\varnothing&1&11&21&2&1&\varnothing
\end{array}
\]
At cuts \(2\) and \(4\) the same matching \(\{14,26,35\}\) gives
a row and a column. To see the difference, list the edges through
each cut by \emph{decreasing} left end and read their right ends.
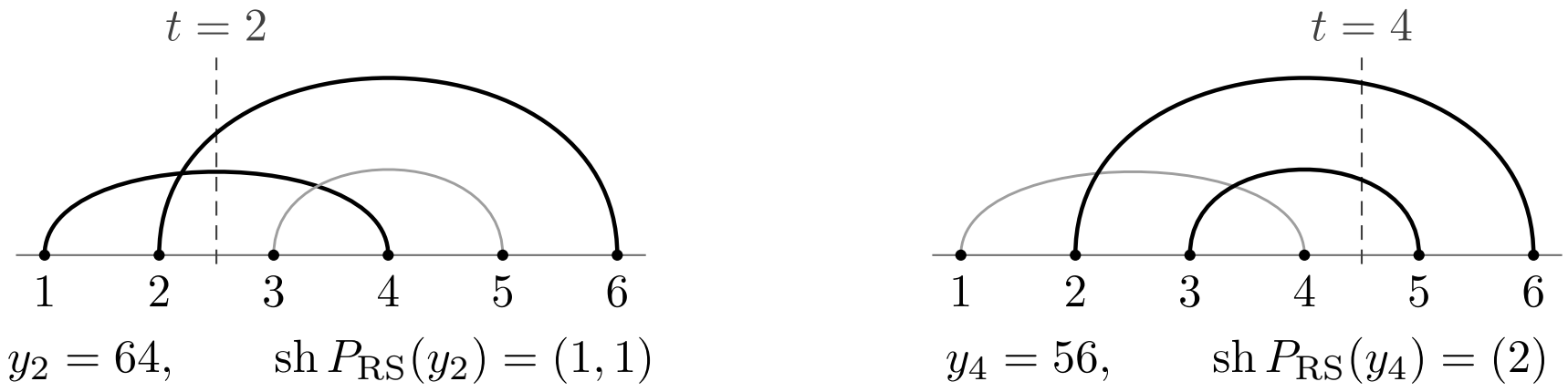
\begin{center}
\begin{tikzpicture}[x=.83cm,y=.72cm,baseline,
  crossing/.style={line width=.85pt},other/.style={black!38,line width=.55pt},
  every node/.style={font=\tablefont}]
  \foreach \offset/\cut/\firstedge/\lastedge/\word/\shape in
    {0/2/crossing/other/64/{(1,1)},8/4/other/crossing/56/{(2)}} {
    \begin{scope}[shift={(\offset,0)}]
      \draw[black!55,thin] (.75,0) -- (6.25,0);
      \draw[black!75,densely dashed] (\cut.5,-.09) -- (\cut.5,1.99)
        node[above] {$t=\cut$};
      \draw[\firstedge] (1,0) .. controls (1,1.12) and (4,1.12) .. (4,0);
      \draw[crossing] (2,0) .. controls (2,2.38) and (6,2.38) .. (6,0);
      \draw[\lastedge] (3,0) .. controls (3,1.15) and (5,1.15) .. (5,0);
      \foreach \i in {1,...,6}
        \fill (\i,0) circle (1.15pt) node[below=1pt] {$\i$};
      \node at (3.5,-1.06) {$y_{\cut}=\word,\qquad \sh P_{\RS}(y_{\cut})=\shape$};
    \end{scope}
  }
\end{tikzpicture}
\end{center}
The words \(64\) and \(56\) give the transposes of the two shapes.
\end{example}

For a matching \(m\), write the edges through the cut
as \(a_k b_k\), with \(a_k\le t<b_k\) and \(a_1>\cdots>a_s\).
Their \emph{crossing word} is \(y_t(m)=b_1\cdots b_s\).
Two edges cross precisely when their letters occur in decreasing
order. Increasing pairs give nestings.

Sundaram's correspondence \cite[Sec.~8]{sundaramthesis} associates
an oscillating tableau to a perfect matching. In Roby's growth
diagram \cite[Prop.~4.3.1]{roby}, \cite[Thm.~5.2]{prw}, the rectangle
across the cut gives the insertion shape of the crossing word
\cite[Thm.~2 and \S3]{krattenthaler06}, \cite[proof of Thm.~6]{cddsy}.

For vacillating tableaux of weight zero, Pappe, Pfannerer, Schilling and Simone construct an
injective map to chord diagrams through a virtualization into oscillating tableaux (in their
sense) of twice the length. It turns promotion into rotation and crystal evacuation into the
anti-transpose of the adjacency matrix \cite[Prop.~3.15]{ppss}. See also \cite{gaetz} for
promotion on fluctuating tableaux, a class that contains vacillating tableaux. Here we attach
the matching to the standard tableau and choose it so that its crossing words give the
transposes of the Proctor shapes.

We obtain the matching by column Beissinger insertion \cite[Defs.~2.10--2.11, Thm.~2.12]{MZ}.
Process \(ab\), \(a<b\), by increasing \(b\). Row-insert \(a\) and
place \(b\) just to the right of the new box. This restores even
row lengths. For example,
\[
 \varnothing\ \xrightarrow{14}\
 \begin{matrix}1&4\end{matrix}\ \xrightarrow{35}\
 \begin{matrix}1&3\\4&5\end{matrix}\ \xrightarrow{26}\
 \begin{matrix}1&2\\3&5\\4&6\end{matrix}.
\]
Remove the largest entry and reverse row insertion from its left
neighbour to find its partner. Repeating gives \(m_T\).

\begin{theorem}[The shape at a cut]\label{thm:E}
For \(T\in\cT_N^0(n)\) and reflection \({}^\vee\) under \(i\mapsto n+1-i\),
\begin{equation}\label{eq:crossingintro}
 \mu_t(T)^{\mathsf T}=\sh P_{\RS}\bigl(y_t(m_T)\bigr)
 \quad(0\le t\le n),\qquad
 m_{\ev T}=m_T^\vee .
\end{equation}
The size of the first \(j\) rows of \(\mu_t(T)\) is the largest
number of edges through the cut covered by \(j\) families of
pairwise crossing edges. For columns replace crossing by nesting.
\end{theorem}

\head{Crystal operators on multisets of edges}
The right ends of the edges will move as we perform the column
moves of Section~\ref{sec:spin}. The key is to follow the
\emph{recording tableau} of the crossing word. It stays fixed
and tells us exactly where each edge comes to rest.
To describe the moves, recall the two-letter cancellation of Section~\ref{sec:walks}. Write $-$
for $i$ and $+$ for $i+1$, then cancel $+-$ pairs. The ordinary lowering operator $\Fop_i$
changes the last surviving minus to a plus, and its partial inverse $\Eop_i$ changes the first
surviving plus to a minus. Both operators act on the insertion tableau and preserve recording
\cite{bumpschilling}, \cite[\S2.2]{tableaux}.

An endpoint may move onto another, so we allow repeated edges but no loops. For such a multiset
$E$, process $ab$ in increasing order of $b$, breaking ties by decreasing $a$. Column-insert
$a$, bumping the first entry greater than or equal to the incoming letter, and place $b$ just
below the new box. This gives the Burge tableau $U(E)$. With distinct letters it transposes
column Beissinger insertion \cite[Rem.~1.1]{MZ}, so $U(m_T)=T^{\mathsf T}$. For each label $p$
let $R_p$ be the set of column indices where $p$ occurs in $U(E)$. For our matching this gives
\[
  (R_n,\ldots,R_1)=(\{u_n\},\ldots,\{u_1\}),
\]
so that we can perform our two moves on the edges themselves. Here $n$ counts positions, whereas
$N$ bounds the width of the starting tableau $T^{\mathsf T}$. Lemma~\ref{prop:edge} below rests
on \cite{JK}, which works in type $D_n$ with $n\ge4$ \cite[\S3.1]{JK}, and we therefore take
$n\ge4$. For $n\le3$, a tableau in $\cT_N^0(n)$ has $n\in\{0,2\}$, its matching is empty or a
single edge, and \eqref{eq:crossingintro} holds directly.

\begin{lemma}[{Burge correspondence, \cite[Thm.~4.6]{JK}}]\label{prop:edge}
The map \(E\mapsto U(E)\) is a bijection onto semistandard tableaux
on \([n]\) with even column lengths. Take any \(N\) at least the
width of \(U(E)\). On \((R_n,\ldots,R_1)\) the two moves are as follows.
\begin{itemize}
\item A transfer from \(R_i\) to \(R_{i+1}\) acts by
\(\widetilde F_i\) on \(U(E)\). Visit the partners \(p\ne i,i+1\)
in decreasing order. At each \(p\) write a minus for each \(ip\),
then a plus for each \((i+1)p\). Cancel \(+-\) pairs and change
the edge at the last surviving minus from \(ip\) to \((i+1)p\).
\item A cancellation removes one copy of \(\{n-1,n\}\).
\end{itemize}
The move is possible exactly when the indicated sign or edge exists.
\end{lemma}

\begin{proof}
We first identify the moves on $(R_n,\ldots,R_1)$ with operations on $U(E)$. Mark $B\setminus A$
by minus and $A\setminus B$ by plus, in increasing order. The surviving minuses are the
successive positive records of $e_z(A,B)$, and the last of them is the first place where the
maximum is reached. For $A=R_{i+1}$ and $B=R_i$ this is the signature of $\col(U(E))$ in colour
$i$, as a column containing both letters cancels internally. So a transfer from $R_i$ to
$R_{i+1}$ is $\Fop_i$ on $U(E)$. For $A=[N]\setminus R_n$ and $B=R_{n-1}$, a column of $U(E)$
gives a minus when it contains both $n-1$ and $n$, a plus when it contains neither, and no sign
otherwise. Empty columns add only trailing pluses. So a cancellation removes the pair $n-1,n$
from the column of $U(E)$ chosen by this signature.

It remains to translate these operations on $U(E)$ into operations on $E$. We use
\cite[Thm.~4.6]{JK} with the following conventions. Let $c_{ba}$ be the multiplicity of the edge
$ab$, $a<b$. This defines an element $\mathbf c$ of the crystal $\mathbf B^J$ of Lusztig data on
the roots $\epsilon_a+\epsilon_b$ \cite[\S3.2]{JK}. The alphabet in \cite{JK} is $\bar
n<\cdots<\bar1$. Rotate the tableau $P^{\searrow}(\mathbf c)=\kappa^{\searrow}(\mathbf c)$ of
\cite[(4.3)]{JK} by $180^\circ$ and remove the bars. The pairs $(\bar b,\bar a)$ are then
processed as in the definition of $U(E)$, so that the rotated tableau is $U(E)$. For instance,
\cite[Ex.~4.5]{JK} becomes $U(E)$ for the eleven edges $15,15,25,35,45,45,24,24,34,13,12$. In
particular $E\mapsto U(E)$ is a bijection onto semistandard tableaux with even column lengths,
by Burge's theorem as recalled in \cite[(4.3)]{JK}.

By \cite[Thm.~4.6]{JK}, the map $\kappa^{\searrow}$ commutes with the Kashiwara operators
$\widetilde e_i$, $1\le i\le n$. On tableaux, the reversed alphabet turns their $\widetilde
e_i$, $i<n$, into our $\Fop_i$, and their $\widetilde e_n$ removes the pair $n-1,n$ from the
column chosen by the signature above \cite[\S4.3]{JK}. On Lusztig data, their $\widetilde e_i$,
$i<n$, is the partial inverse of the operator $\widetilde f_i$ of \cite[Thm.~2.1]{JK}, computed
with the signature of \cite[Prop.~3.2]{JK}. On $\mathbf B^J$ the third factor of that signature
vanishes, as it only involves roots $\epsilon_a-\epsilon_b$. The other two factors visit the
partners $p$ of $i$ and $i+1$ from $n$ down to $i+2$, then from $i-1$ down to $1$. At each $p$
they write a minus for each edge $ip$, then a plus for each edge $(i+1)p$ \cite[Ex.~3.8]{JK}.
Moving the edge at the last surviving minus from $ip$ to $(i+1)p$ is the edge rule of the lemma.
Finally, their $\widetilde e_n$ subtracts one from the multiplicity of the first root
$\epsilon_{n-1}+\epsilon_n$ of their convex order \cite[(2.3), (3.1)]{JK}. This removes one copy
of $\{n-1,n\}$. The proof of \cite[Thm.~4.6]{JK} uses \cite[\S5.4, Lem.~5.15(3)]{JK} in the
preprint numbering. We use the corrected argument. In the published numbering, the corrigendum
to \cite{JK} revises Lemma~5.12 and the proof of Lemma~5.14(2).
\end{proof}

\begin{proof}[Proof of Theorem~\ref{thm:E}]
Fix a cut after \(t\). Use just the moves on \(R_n,\ldots,R_{t+1}\),
including cancellation if \(t\le n-2\), until they stop. Call the
resulting multiset \(E_t\). These moves keep the width at most
\(N\) and use no information from the other sets. Thus by
Proposition~\ref{prop:hi} the final sets are the columns
\begin{equation}\label{eq:cutdegrees}
 C_j\bigl(H(u_n\cdots u_{t+1})\bigr)
   =\{a:n+1-j\in C_a(U(E_t))\}\qquad (1\le j\le n-t).
\end{equation}
Their lengths count the edges incident with \(n,n-1,\ldots,t+1\), respectively.

The edges through the cut keep their distinct left ends. Write \(y\)
for their changing word of right ends. At each \(t<i<n\) the
signature splits in partner order as
\[
     \underbrace{\text{edges wholly to the right}}_{p>t}
     \qquad
     \underbrace{\text{signature of }y}_{p\le t}.
\]
Only an initial segment of the surviving minuses of the second
block can cancel against the first. Hence a move that changes
\(y\) acts by \(\widetilde F_i\), preserving \(Q=Q_{\RS}(y)\).
This is the invariant we follow. Consider now the final word.
No minus surviving in the first block can cancel against the
second. At rest, the first block therefore has at least as many
pluses as minuses. Within the subgraph on the right, the degrees
decrease weakly in the order \(n,n-1,\ldots,t+1\). If the subgraph
had an edge, \(n\) would have a neighbour \(a\). But \(a=n-1\)
allows a cancellation, and for \(a<n-1\) the signature at \(a\)
starts with a minus.

Only the second block remains. No minus survives, so every
prefix of the final \(y\) has weakly decreasing counts of
\(n,n-1,\ldots,t+1\). Complementing the letters therefore gives
the row word of a standard tableau \(S\). The reverse complement
of \(y\) is \(w_S\), which records both \(\ev S\) and \(\ev Q\)
by \eqref{eq:RSrow} and \eqref{eq:suffix} on the alphabet \([n]\).
Thus \(S=Q\),
or equivalently
\begin{equation}\label{eq:rightend}
 \text{final right end at }a_k=n+1-\text{row of \(k\) in \(Q\)}.
\end{equation}
Row \(j\) of \(Q\) now counts column \(j\) of \eqref{eq:cutdegrees}.
This proves the shape formula, and Greene's theorem \cite{greene}
gives both maxima.

Reflecting the edges reverses partner order and exchanges signs.
The last surviving minus at \(i\) becomes the first surviving
plus at \(n-i\). Thus \(U(E)\mapsto U(E^\vee)\) reverses content
and interchanges \(\widetilde F_i\) and \(\widetilde E_{n-i}\).
Reverse complementation on words also reverses the signatures
and exchanges signs. Since it preserves Knuth equivalence,
it induces a map on tableaux with these same properties.

To see uniqueness, apply lowering operators until none is
possible. Both images of this last tableau are killed by every
\(\widetilde E_i\) and have the same content. Their column words
are therefore reversed lattice words, so \eqref{eq:RSrow}
forces the same insertion tableau. Reversing the steps gives
equality everywhere. This is the usual characterization of
the Sch\"utzenberger involution \cite{bzinvolution,bumpschilling}.
On standard tableaux reverse complementation induces
evacuation \cite[Thm.~A1.2.10]{stanley}. It commutes with
transposition, giving \(m_{\ev T}=m_T^\vee\).
\end{proof}

To see the moves in Example~\ref{ex:six}, take the cut after $3$. In the matching
$\{14,26,35\}$, the signature for $i=4$ is $+-$, so first move $35$ to $36$ in colour $5$. The
edge $14$ can now move to $15$. The crossing word changes from $564$ to $664$ to $665$, with
recording tableau $12/3$ throughout. Thus $E_3=\{15,26,36\}$ and $U(E_3)=135/266$. The two $6$'s
lie in columns $2,3$ and the $5$ in column $3$, so \eqref{eq:cutdegrees} recovers the entire
tableau $23/3$.

\begin{corollary}\label{cor:cuts}
For \(T\in\cT_N^0(n)\), \(G_N(T)=\mu(T)\) and
\(G_N(\ev T)=\rev G_N(T)\).
\end{corollary}
\begin{proof}
Reflection preserves crossings and takes cut \(t\) to \(n-t\).
All the row sums in Theorem~\ref{thm:E} are therefore preserved, so
\begin{equation}\label{eq:even-reflection}
               \mu(\ev T)=\rev\mu(T).
\end{equation}
Now apply \eqref{eq:labels}.
\end{proof}

\head{Ordinary recording} In Section~\ref{sec:open} we saw that on the path of $332$ the ejected
letters $112$ put the labels in the rows of $\Qord(332)$. This holds for every word, whatever
the endpoint of its path, because both readings respect prefixes.

\begin{theorem}[Ordinary recording]\label{thm:record}
For every word \(w\) on \([N]\),
\[
                    Q(\Gamma(w))=Q_{\RS}(w).
\]
\end{theorem}
\begin{proof}
Complete \(w\) to \(wz\) by Proposition~\ref{prop:complete}.
By Lemma~\ref{lem:terminal} we can write \(wz=w_{\ev T}\) for
a tableau \(T\) with even rows. Then
\[
       Q_{\RS}(wz)=T,\qquad
       \Gamma(wz)=G_N(T)=\rev\Gamma(w_T)
\]
by \eqref{eq:RSrow} and Corollary~\ref{cor:cuts}. The last path
reads \(T\) by Corollary~\ref{cor:read}. Keep the first \(|w|\)
labels on both sides.
\end{proof}

\begin{proof}[Proof of Theorem~\ref{thm:A}]
For \emph{any} \(T\) of shape \(\lambda\) with at most \(N\) rows,
the path of \(w_{\ev T}\) now reads \(T\) and ends at a column by
\eqref{eq:RSrow}. Uniqueness in Corollary~\ref{cor:read} gives
\begin{equation}\label{eq:columnpath}
             \Gamma(w_{\ev T})=\rev\Gamma_{C_\lambda}(w_T).
\end{equation}
When the rows have common parity \(\delta\), that column is
$D_\delta$. Since $\ev$ is an involution, Corollary~\ref{cor:read} and
\eqref{eq:columnpath} give the bijectivity of $G_N$. Equation~\eqref{eq:covariance} gives
\(G_N(T)=\sigma^\delta\rev G_N(\ev T)\).
Now fold and use Lemma~\ref{lem:lifts}.
\end{proof}

\section{Riordan paths and Rubey's conjecture}\label{sec:rubey}

For $N=3$ the number of tableaux in $\cT_3^{\mathrm u}(n)$ is the $n$th Riordan number
\cite[Cor.~5.5(3)]{okada}, \cite[Thm.~11, Rem.~12]{hsw}, and we now compare Proctor insertion
with Jagenteufel's bijection. In this section the height of a path is the size of $f\mu$, not
the height $c_1$ of $\mu$. Read the upper path of Figure~\ref{fig:first} from left to right.
Each step gives a row number $u$ and leaves a row $W$ whose length is the new height of the
path.
\[
\begin{array}{@{}c@{\quad}ccccccc@{}}
 \text{step} &&1&1&0&-1&0&-1\\
 W &\varnothing&1&22&13&1&3&\varnothing\\
 u &&1&1&2&3&2&3
\end{array}
\]
The last line gives $12/35/46$, and counting entries smaller than $3$ in each row gives
$0,1,2,1,1,0,0$. We keep track of the first entry separately because only its column changes
under complementation.

\begin{theorem}[Rubey's conjecture]\label{thm:C}
\(J_3=F_3\) on \(\cT_3^{\rm u}(n)\). Hence \eqref{eq:rubey} holds.
\end{theorem}

\begin{proof}[Proof of Theorem~\ref{thm:C}]
Lift the path by Lemma~\ref{lem:lifts}(b) and undo insertions
as in \eqref{eq:QP}. By Corollary~\ref{cor:read} the outputs \(u\)
give the rows of \(F_3^{-1}\). Of the two complementary tableaux
at height \(h\), keep the one with shorter first column. It is a row
\[
       W=1^x2^{r-x}3^{h-r},\qquad x\in\{0,1\},\qquad r=\deg_1(W).
\]
Indeed \(d_W(1)\le0\) allows at most one \(1\), so the first
degree counts exactly the entries smaller than \(3\).

Jagenteufel's Algorithm~6 computes \(J_3^{-1}\) on closed paths
of even length \cite[Thm.~48, Cor.~53]{jag18}. It keeps the height
\(h\), the number \(o=\mathrm{odm}\) of open double or marked edges,
the number \(a_0\) of active zeros and the number \(e=\mathrm{ce}\)
of closed edges. We claim that these counters describe \(W\) as follows.
Write \(a=a_0\bmod 2\), and let the tail consist of all entries
after the first.
\begin{equation}\label{eq:counter-invariant}
   o=\#\{\text{threes in the tail}\},\qquad
   a=\ind[W\text{ starts with }3],\qquad x\equiv h-e\pmod 2 .
\end{equation}
In particular \(r=h-o-a\). For the last congruence it suffices
to check that the outputs agree. Indeed \(e\) counts outputs other
than \(1\), and the parity of \(h-x=m_2(W)+m_3(W)\) changes precisely
on those steps. Cancellations remove equal pairs and complementation
toggles both multiplicities modulo two.

All counters start at zero. Let \(W'\) be the row after one step.
By \eqref{eq:covariance}, reinserting \(u\) into \(W'\) gives \(W\)
on a rise or fall and \(W^*\) on a level step, the only step that
changes sides. We verify the following common rule, with \(h\)
measured before the step.
\[
\begin{array}{@{}lcl@{}}
 \toprule
 \text{step}&r'&\text{row }u\\
 \midrule
 \text{rise}&r+1&1\\
 \text{fall}&\min(r,h-1)&\max W\\
 \text{level}&|r-1|&2\text{ if }r\ge2\text{ or }x=1,\quad 1\text{ otherwise}\\
 \bottomrule
\end{array}
\]

\emph{Rise.} Prepend \(1\), or replace an initial \(1\) by \(22\).
Reinserting \(1\) cancels two ones or two twos, respectively.
Any initial three joins the tail. Thus Algorithm~6 adds \(a\)
to \(o\), clears \(a\) and outputs \(1\).

\emph{Fall.} Delete the last letter and output it. For \(h>1\)
this is a three if \(o>0\), consuming one such three, and a two
otherwise. For \(h=1\) the algorithm first adds \(a\) to \(o\)
and clears \(a\). It thus detects a lone three. Otherwise it
outputs \(1\) for \(e\) even and \(2\) for \(e\) odd, as required
by \eqref{eq:counter-invariant}.

\emph{Level step.} Undo ordinary insertion from the bottom box
of \(W^*\). If \(o<h-1\), the tail contains a two. The bottom
entry is then \(3\), so it displaces the rightmost \(2\),
increasing \(o\) by one and giving output \(2\).
If \(o=h-1\), the tail consists entirely of threes and is unchanged.
Only the first column matters.
\[
\begin{array}{c@{\qquad}c@{\qquad}c}
 W & W' & u\\
 \midrule
 1\,3^{h-1} & 3^h & 2\\
 2\,3^{h-1} & 3^h & 1\\
 3^h & 2\,3^{h-1} & 1 .
\end{array}
\]
Thus \(a\) toggles and the output is \(2\) exactly when \(h-e\)
is odd. These are precisely the two branches of Algorithm~6
that can occur, since the tail has length \(h-1\).

This proves \eqref{eq:counter-invariant} and equality of the
outputs by induction. For odd length Jagenteufel appends \(1,0,-1\)
and discards the last three labels
\cite[\S3.2.1, Lem.~38, Cor.~56]{jag18}. Neither reading changes
an earlier output, so the equality holds for both parities.
Theorem~\ref{thm:A} now gives \eqref{eq:rubey}.
\end{proof}

For odd \(N\ge5\) this argument does not identify \(F_N\) with
the map in Jagenteufel's Conjecture~6.37 \cite{jag19}.
For $N=3$, $J_3^{-1}$ extends from Riordan to Motzkin paths, in which level steps at zero are
admitted. Replace the first such step, if any, by a rise. This gives all vacillating tableaux
for $N=3$ ending at height zero or one, each once. For a path ending at one, undo the change at
the last departure from zero. These are precisely the images under $f$ of the oscillating
tableaux ending at a column, so Corollary~\ref{cor:read} gives a bijection from Motzkin paths to
standard tableaux with at most three rows, which agrees with $J_3^{-1}$ on Riordan paths.

This is the extension used by Amaral, Gil and Weiner
\cite[\S2, Thm.~4.1]{agw} to answer the question in \cite[\S6]{hsw},
applied here to \(J_3^{-1}\). We can omit the final fall since its
label would be deleted and earlier labels stay put. For instance,
\((1,-1,0)\) becomes \((1,-1,1)\). Appending a fall gives
\((1,-1,1,-1)\), which corresponds to \(1234\) by
Example~\ref{ex:intro}. Deleting \(4\) gives \(123\), just as
the first three steps do on their own.

\section{Two tableaux at a cut}\label{sec:split}

Two tableaux of the same shape are attached to a cut in the recording path of a word. One is the
Proctor insertion tableau of the prefix, the other the tableau obtained by reading the path
forwards as in Section~\ref{sec:open}. For example, for $N=3$ the word $33$ has Proctor
insertion tableau $R=33$, whereas reading its path $\varnothing,1,2$ forwards by \eqref{eq:QP}
gives $P=22$. In this section we explain how the two tableaux are related.

\head{Joining two paths}
Let a word \(w\) have Proctor path \(\Gamma\) ending at \(\mu\).
Write \(R=H(w)\) and \((Q,P)\) for the forward reading of
\(\Gamma\). Complete \(w\) to \(wz\), with \(H(wz)=\varnothing\).
In the path of \(wz\), the two halves read from the ends give
\[
 \begin{array}{c@{\qquad}c@{\qquad}c}
 \text{path to }\mu&\text{tableau $Q$}&\text{tableau at the cut}\\
 \midrule
 \Gamma(w)&Q_{\RS}(w)&P\\
 \rev\Gamma_R(z)&S&R
 \end{array}
 \qquad (z=w_S).
\]
Indeed the second reading undoes the insertions of \(z\).
Equivalently, any two oscillating tableaux ending at \(\mu\) can be joined
in this way. Follow the first and then the reverse of the second.
The resulting closed path has a unique word ending at the empty
tableau, by Theorem~\ref{thm:proctor}.

\begin{lemma}\label{lem:minimal}
For \(R\in\Orb_N(\mu)\), we have \(|\partial R|\ge|\mu|\).
There is exactly one tableau \(R_\mu\) attaining equality,
and \(\partial R_\mu=\mu\).
\end{lemma}
\begin{proof}
A shortest completion of \(R\) has length \(|\partial R|\) and
must remove all \(|\mu|\) boxes, so \(|\partial R|\ge|\mu|\). Conversely, a path of length
\(|\mu|\) to \(\mu\) only adds boxes. Realize it by Proctor's
bijection. Since every insertion is ordinary, its recording tableau
is its chain of shapes by Theorem~\ref{thm:record}.

There is exactly one such chain for each \(Q\in\SYT(\mu)\).
By Theorem~\ref{thm:B}, \(\mathcal P_N(\mu,\mu)\) is therefore
a singleton. The lower bound forces its member to have
\(\partial R=\mu\), and any case of equality yields such a chain.
\end{proof}

\head{Dependence on the ordinary insertion tableau}
The two tableaux depend only on the ordinary insertion tableau.
For \(R\) this is Proposition~\ref{prop:hi}. For \(P\), watch
where ordinary insertion puts the boxes of a completion.

\begin{corollary}\label{cor:split}
For \(\ell(\lambda)\le N\) there is a bijection
\begin{equation}\label{eq:split}
 \SST_N(\lambda)\ \longrightarrow\
 \bigsqcup_{\mu\in\cO_N}\Orb_N(\mu)\times\mathcal P_N(\lambda,\mu),
 \qquad P_{\RS}(w)\longmapsto(R,P).
\end{equation}
For a fixed \(P\) the tableau \(A_{\lambda,P}\) corresponding to
\((R_\mu,P)\) can be found by ordinary reverse insertion. Start at
\(Y_{\lambda+m(P)}\), where \(m(P)=(m_i(P))_{i=1}^N\), and remove
corners in the rows listed by \(\col(P)\), in that order.
\end{corollary}
\begin{proof}
Choose any completion \(z\) of \(R\). Insert it into \(P_{\RS}(w)\)
and let \(v\) list the rows of the new boxes. By
Theorem~\ref{thm:record}, \(v\) is also the sequence ejected by
\eqref{eq:QP} after the cut. Reading back from the empty tableau gives
\[
                         P=H(\rev v).
\]
Thus any word with the same insertion tableau gives the same pair,
since the same completion works.

Fix any \(Q\in\SYT(\lambda)\). Words recording \(Q\) correspond
to insertion tableaux of shape \(\lambda\). By Proctor's bijection,
Theorem~\ref{thm:record} and Theorem~\ref{thm:B}, the same
words correspond to all pairs on the right of \eqref{eq:split}.
This proves bijectivity.

For the last assertion close the path of \((Q,P)\) by adjoining
the row indices \(\rev\col(P)\) to the row word of \(Q\).
By \eqref{eq:branching} this builds an even-row tableau of shape
\(\lambda+m(P)\). Its added steps remove boxes only, since in
reverse they insert \(\col(P)\) from the empty tableau to \(P\).
The completion of the other tableau has length \(|\mu|\),
so that tableau is \(R_\mu\) by Lemma~\ref{lem:minimal}.
The completed word inserts ordinarily to \(Y_{\lambda+m(P)}\)
by \eqref{eq:RSrow} and Lemma~\ref{lem:terminal}. Undo its last
\(|\mu|\) insertions to obtain \(A_{\lambda,P}\).
\end{proof}

For the cut after \(33\) the other half of \(332121\) returns
in four steps. A shortest return from the \emph{shape} takes only
two. It selects \(R_{(2)}=22\). Indeed \(P=22\) and
\(\lambda=(2)\), so \(\lambda+m(P)=(2,2)\). Undoing two
insertions in row two gives
\[
                11/22\ \longrightarrow\ 12/2\ \longrightarrow\ 22 .
\]
Thus \(33\) and \(22\) have the same path. Their shortest
completions, \(2121\) and \(11\) respectively, have different lengths.

\section{Comparison with Watanabe's correspondence}\label{sec:comparison}

Throughout this section $N\ge3$. We compare Proctor insertion with Watanabe's AI insertion
\cite{tableaux}. When two oscillating tableaux have the same image under $f$, as in
Figure~\ref{fig:even-fold}, Watanabe distinguishes them by a sign. We read this sign with the
two tableaux of Section~\ref{sec:split}. The first one explains the passage from $\Gamma$ to
$f\Gamma$, and the second one allows us to recover $\Gamma$, even when the two complementary
shapes coincide.

\head{AI tableaux and the operator $\Kw$}
Write $h(T)=\ell(\sh T)$. An AI tableau is an $N$-orthogonal tableau of height at most $k$.
Watanabe's condition on the second column \cite[Def.~2.5.1]{tableaux} amounts to requiring that
$[N]\setminus C_1$ and $C_2$ form a semistandard tableau.
Start with \(T_0=P_{\RS}(w)\). At each step complement the first
column and rectify by ordinary insertion. Write \(T_{j+1}=\Kw T_j\)
for this operation, Watanabe's \(K_1\). His insertion tableau
\(\pa(w)\) is the first AI tableau in the sequence
\cite[Def.~2.5.8]{tableaux}. For \(N=3\) the insertion from the
introduction gives
\[
       22/33\ \xrightarrow{\ \Kw\ }\ 12/3
             \ \xrightarrow{\ \Kw\ }\ 22 .
\]
The two complements have cancelled the two $3$'s, as in Section~\ref{sec:spin}. The next lemma
shows how the heights $h(T_j)$ determine which of the two limiting tableaux is $\pa(w)$.

\begin{lemma}\label{lem:phase}
The even iterates stabilize at \(H(w)\), the odd ones at \(H(w)^*\).
To find which one Watanabe selects, it suffices to watch the height.
Put \(\chi(w)=\min\{j:h(T_j)\le k\}\bmod 2\). Then
\begin{equation}\label{eq:phase}
 \pa(w)=
 \begin{cases}
 H(w)&\chi(w)=0,\\
 H(w)^*&\chi(w)=1.
 \end{cases}
 \qquad
 \sh\pa(w)=f\sh H(w).
\end{equation}
\end{lemma}
\begin{proof}
For a tableau \(T\), let \(\Omega\) consist of the letters at which
\(d_T\) sets a new positive record. Each belongs to both columns.
By \eqref{eq:firstcol}, rectifying
the first two columns after complementation gives
\[
    \bigl(([N]\setminus C_1)\cup \Omega,\ C_2\setminus \Omega\bigr).
\]
This already gives the final first column, since the original
tail \(C_2,C_3,\ldots\) was straight. Thus the remaining transfers
rectify the tail alone. Complement again. By Knuth equivalence,
\(\Kw^2T\) simply deletes \(\Omega\) from both original columns and
rectifies.

Hence every second iterate is the rectification of a subword.
Its height cannot increase, and its size drops until the tableau
is orthogonal. By Lemma~\ref{lem:rect},
\(H(\Kw T)=H(T)^*\), so the even iterates
end at \(H(T_0)=H(w)\) by Proposition~\ref{prop:hi}.
On orthogonal tableaux \(\Kw\) is just \(*\).

Once the height is at most \(k\), it stays so every other step.
Unless the current tableau is already AI, the intervening height
is \(N-h(T)+|\Omega|>k\). Thus the first height at most \(k\) and
the first AI tableau occur at indices of the same parity.
\end{proof}

\head{Components of the AI-crystal}
Recall the forward walk \eqref{eq:foldwalk} on \(i,i+1\).
Its final height \(\deg_i(w)\) is Watanabe's degree.
His operator in colour \(i\) uses the ordinary crystal operators
\cite[Cor.~2.3.7]{tableaux},
\[
 \tilB_i=
 \begin{cases}
  \widetilde E_i & \varphi_i\text{ even},\\
  \widetilde F_i & \varphi_i\text{ odd}.
 \end{cases}
 \qquad\qquad
 21\ \xleftrightarrow{\ 2\ }\ 31\
    \xleftrightarrow{\ 1\ }\ 32 .
\]
In the reduced subword \(i^{\varphi_i}(i+1)^{\varepsilon_i}\),
\(\widetilde E_i\) changes the first \(i+1\) to \(i\), and
\(\widetilde F_i\) changes the last \(i\) to \(i+1\). A missing
letter gives zero. Thus \(\tilB_iw=0\) at final height zero.
Otherwise there is a simple rule on the original word,
\begin{equation}\label{eq:lastdeparture}
 \tilB_i\ \text{interchanges \(i\) and \(i+1\) at the last
 departure from zero.}
\end{equation}
Indeed, cancelling \(i+1,i\) erases a stretch
\(d\to d+1\to d\), which cannot contain this departure.
On the reduced word the walk alternates between zero and one
and then climbs. This gives exactly the indicated letter.

The change leaves the entire walk intact, since both letters
take zero to one. It is therefore an involution wherever defined.
On every prefix it either does nothing or acts by the same rule.
The connected components for these operators are the components of Watanabe's AI-crystal of words \cite[\S2.3]{tableaux}.

\begin{lemma}\label{lem:fibres}
The words with a given recording oscillating tableau \(\Gamma\) ending at \(\mu\)
form one component of the AI-crystal. On it \(\chi\) and \(Q_{\RS}\) are constant,
and \(H\) is a bijection onto \(\Orb_N(\mu)\) intertwining the
\(\tilB_i\), acting on tableaux via their column words.
\end{lemma}
\begin{proof}
Ordinary insertion and \(\Kw\) commute with the AI operators
\cite[\S2.2, Prop.~2.4.6]{tableaux}. Hence at the ends of any
edge the tableaux \(T_j\) have the same shape for every \(j\).
Their first heights at most \(k\) give the same \(\chi\),
and their stable even iterates show that \(H\) intertwines
the operators. Applying this to each prefix fixes \(\Gamma\).
Each move is an ordinary crystal step, so it also preserves
\(Q_{\RS}\) by \cite[\S2.2]{tableaux}.

By Theorem~\ref{thm:proctor}, \(H\) maps this path fibre bijectively
onto \(\Orb_N(\mu)\). If necessary, complement the first column.
This identifies the latter graph with the AI tableaux of shape
\(f\mu\), connected by \cite[Thm.~3.3.6(1)]{tableaux}.
\end{proof}

\head{Watanabe's signs}
Watanabe's recording symbol \(Q^{\AI}(w)\) encodes a path \(V(w)\)
with shapes \(\sh\pa(w_{\le t})\) \cite[\S4.2, Lem.~4.2.4]{tableaux}.
For $N=2k$ it records a sign at each departure from height $k$.
The test uses ordinary insertion \cite[Prop.~4.1.4(2), \S4.2]{tableaux},
\begin{equation}\label{eq:sign}
 \mathrm{sign}_t=+\iff h\bigl(\pa(w_{<t})\leftarrow w_t\bigr)=k+1 .
\end{equation}

Here \(\pa(w_{<t})\) is computed from the entire prefix as in
\cite[\S4.2]{tableaux}. The distinction matters. For \(N=4\)
and \(u=12132\), we have \(\pa(u)=22/3\) and \(\pa(u1)=1/3\).
Normalizing \(22/3\leftarrow1\) instead gives \(2/4\).
On the next \(1\) the correct tableau \(1/3\) gives a negative
sign, whereas \(2/4\) would give a positive one.

For example, take \(4321\) and \(2121\), still with \(N=4\). The first two letters give
\(3/4\) and \(1/2\), respectively. Inserting \(2\) creates a third
row only for \(3/4\), giving signs \(+\) and \(-\).

\begin{theorem}\label{thm:comparison}
The shapes of \(V(w)\) form \(f\Gamma(w)\). Write
\(\chi_t=\chi(w_{\le t})\). In even dimension, at each departure from height $k$,
\begin{equation}\label{eq:signrule}
          \mathrm{sign}_t=+\iff \chi_t\ne\chi_{t-1}.
\end{equation}
For every \(N\ge3\), \(V\) and \(\Gamma\) have the same fibres.
\end{theorem}
\begin{proof}
Apply \eqref{eq:phase} to every prefix. At a departure from height $k$ put
\(A=\pa(w_{<t})\). By \eqref{eq:covariance},
\(A\leftarrow_{\rm c}w_t\) is \(H(w_{\le t})\) complemented
if \(\chi_{t-1}=1\). Thus it is \(\pa(w_{\le t})\) when the
parities agree and its complement when they differ. The two
heights are \(k-1\) and \(k+1\), respectively.

The criterion \eqref{eq:sign}, which uses ordinary insertion, gives the same answer. When $A\ins
w_t$ adds a box, it coincides with $A\leftarrow w_t$. When it removes a box, the height of
$A\leftarrow w_t$ is one more than that of $A\ins w_t$ by Proposition~\ref{prop:hi}, hence $k$.
This proves \eqref{eq:signrule}. Finally, $\Gamma(w)$ determines every $\chi_t$ by
Lemma~\ref{lem:fibres}. Conversely, given $\Gamma(w_{<t})$, the sign determines $\chi_t$ at a
departure. Since $\pa(w_{\le t})$ then has height $k-1$, the new first column of $H(w_{\le t})$
has height $k-1$ if $\chi_t=0$ and $k+1$ otherwise. These are the only choices by
Lemma~\ref{lem:lifts}.
\end{proof}

To find $\chi_{t-1}$ from $\Gamma(w_{<t})$, use the pair already computed in \eqref{eq:QP}. For
$(Q,P)$ with $\sh Q=\lambda$, start Lemma~\ref{lem:phase} at $A_{\lambda,P}$ of
Corollary~\ref{cor:split}. This is the ordinary insertion tableau of a word with that prefix
path.

Take \(332121\) with \(N=4\). After four steps we have
\(Q=12/3/4\) and \(P=2/3\). Reverse ordinary insertion in rows
\(3,2\) gives
\[
  11/22/33\ \longrightarrow\ 12/23/3\ \longrightarrow\
  13/2/3=P_{\RS}(3321)\ \xrightarrow{\ \Kw\ }\ 3/4 .
\]
Thus \(\chi_4=1\). The next letter \(2\) gives \(2/3/4\) by ordinary
insertion into \(3/4\), so the sign is positive. Hence \(\chi_5=0\)
and the oscillating tableau continues below height $k$, at the single box $1$.
In this way the reconstruction of $\Gamma(w)$ from $V(w)$ and the computation of $\Qord(w)$
proceed together. By Theorem~\ref{thm:record} this gives the explicit map sought in \cite[end of
\S4.3]{tableaux}. For fixed recording tableau $Q$ and endpoint $\mu$ of the lift,
Theorem~\ref{thm:B} indexes the possible $V$ by $\cP_N(\sh Q,\mu)$. See Remark~\ref{rem:jk} for
the relation with the rule of Jang and Kwon.

\section{The quantum decomposition}\label{sec:quantum}

We continue to assume $N\ge3$ until Corollary~\ref{cor:mult}. We show that Proctor insertion is
the crystal limit of a decomposition of the tensor powers under the type AI quantum symmetric
pair, extended by a reflection (Theorem~\ref{thm:lift}).
The words \(11\) and \(22\) have the same ordinary recording tableau.
Their Proctor paths end at \(\varnothing\) and \((2)\).
One can already tell them apart by \(\deg_1\), which is zero
on \(11\) and two on \(22\).
In general the degrees and letter parities on a fibre determine its endpoint
(Lemma~\ref{lem:max}). In the tensor power we find each endpoint when it first appears. At that
time every step has added a box, so that ordinary insertion suffices.

\head{Degree maxima on a fibre}
Take \(N=5\) and a path ending at \((3,1)\). Among words with this
path, maximize \(\deg_1\), then \(\deg_3\). We can also start at
the other end of the alphabet. Here is a maximizing tableau
for each order.
\[
 \begin{array}{c@{\qquad}c@{\qquad\qquad}c@{\qquad}c}
 \begin{matrix}2&2&2\\4&&\end{matrix}
 &(\deg_1,\deg_3)=(3,1)&
 \begin{matrix}3&5&5\\5&&\end{matrix}
 &(\deg_4,\deg_2)=(3,1)
 \end{array}
\]

On the complex span of the fibre write \(D_{i,d}\) for projection
onto the words of degree \(d\) in colour \(i\), and put
\(S_a w=(-1)^{m_a(w)}w\). Extend \(\tilB_i\) linearly.
Consider the two lists
\[
 d^+=(\deg_{2j-1})_{j=1}^k,\qquad
 d^-=(\deg_{N+1-2j})_{j=1}^k .
\]

\begin{lemma}\label{lem:max}
On a fibre ending at \(\mu\), both lexicographic maxima equal
\(\rho=f\mu\). If \(2\ell(\rho)<N\), then \(S_N\) at the first
maximum and \(S_1\) at the second have the same sign,
\[
       +1\ \text{for }\mu=\rho,\qquad -1\ \text{for }\mu=\sigma\rho.
\]
At the first maximum the letter parities distinguish the words.
The fibre spans are simple under \(\tilB_i,D_{i,d},S_a\), and are
isomorphic exactly for equal endpoints.
\end{lemma}

\begin{proof}
By Lemmas~\ref{lem:walk} and~\ref{lem:fibres} we can work on the
tableaux \(H(w)\). Complement the first column if necessary to get
shape \(\rho\). This preserves degrees and reverses every parity.

Take the first \(r\) colours \(J\) in either list. Their letter
pairs are disjoint. Two members of a pair in one column cancel,
so a column of height \(h\) contributes at most \(\min(h,r)\)
unpaired letters. Hence
\[
   \sum_{i\in J}\deg_i\le\sum_{\text{columns }C}\min\{|C|,r\}
                       =\rho_1+\cdots+\rho_r .
\]
Equality for every \(r\) requires each column of height \(h\)
to take one letter from each of the first \(h\) pairs.
Taking the larger letters attains all the bounds. The columns are
\[
      2,4,\ldots,2h
      \qquad\text{or}\qquad
      N-2h+2,N-2h+4,\ldots,N .
\]
Rows increase weakly and row \(j\) has entries at least \(2j\),
which gives \eqref{eq:orth}. If \(2\ell(\rho)<N\), the required
pairs omit \(N\) in the first order and \(1\) in the second.
Undoing the possible complement gives the signs.

At the first maximum row \(j\) contains only \(2j-1,2j\).
If the smaller letter occurs \(b\) times, the reduced word in
this colour gives
\(\rho_j=\deg_{2j-1}=\rho_j-b+(b\bmod2)\).
Thus \(b\) is zero or one and its parity fixes the row.

The joint projections therefore isolate a single word. Moving
it on either side of its projection by the partial involutions
\(\tilB_i\) gives every matrix unit, by connectedness.
The maxima and signs recover \(\mu\). For equal \(\mu\), matching
equal tableaux identifies all the operators.
\end{proof}

\head{The action on words}
The type AI quantum symmetric pair deforms
\(\mathfrak{so}_N\subset\mathfrak{sl}_N\)
\cite{letzter99,letzter02,kolb}. Watanabe's lift of Berele
insertion uses type AII \cite[Thm.~6.1.3(2)]{watanabeAII}.
Here we include a reflection to distinguish the associated shapes $\mu$ and $\sigma\mu$.
Work over \(\mathbb C(q)\), with conjugation fixing \(q\).
Give \(M_t=X^{\otimes t}\) the orthonormal word basis \(\e_w\),
where \(X\) is the vector module of \(U=U_q(\mathfrak{sl}_N)\).
On \(X\), \(E_i,F_i\) are the matrix units at \((i,i+1),(i+1,i)\)
and \(K_i\e_a=q^{\delta_{a,i}-\delta_{a,i+1}}\e_a\).
We use \(\Delta E_i=E_i\otimes1+K_i\otimes E_i\) and
\(\Delta F_i=F_i\otimes K_i^{-1}+1\otimes F_i\)
\cite[\S2.2]{based}. Thus \(F_i^*=q^{-1}E_iK_i^{-1}\) and
the self-adjoint generators of \(U^\imath\) satisfy
\begin{equation}\label{eq:generators}
 B_i=F_i+q^{-1}E_iK_i^{-1},\qquad
 \Delta B_i=B_i\otimes K_i^{-1}+1\otimes B_i .
\end{equation}
On \(X\), \(B_i\) swaps \(\e_i,\e_{i+1}\) and kills the other letters.
Adjoin \(S_N\), acting by parity as above. Conjugating by \(S_N\)
negates \(B_{N-1}\) and fixes the other generators.
Write \(\du\) for this extension.

Say \(v\) has weight \(a\) in colour \(i\)
if \(B_i v=[a]_q v\), where \([a]_q=(q^a-q^{-a})/(q-q^{-1})\).
On \(v\otimes\e_i,v\otimes\e_{i+1}\) the matrix and eigenvectors are
\[
 B_i=\begin{pmatrix}q^{-1}[a]_q&1\\1&q[a]_q\end{pmatrix},
 \qquad
 \binom{1}{q^a},\ \binom{1}{-q^{-a}}
 \quad\text{of weights }a+1,\ a-1 .
\]
Other letters leave \(a\) unchanged. Starting at weight zero
gives the whole spectrum and
\begin{equation}\label{eq:parityspectral}
 S_iS_{i+1}=(-1)^a\id\quad\text{on weight }a .
\end{equation}
Thus the \(B_i\) and either \(S_N\) or \(S_1\) recover all \(S_a\).

We use two specializations. At \(1\) evaluate regular functions of
\(q\). At infinity take the constant term in \(q^{-1}\) of a regular
function. Write \(\Ai=\mathbb C(q)\cap\mathbb C[[q^{-1}]]\),
\(L_t=\bigoplus_w\Ai\e_w\), and use a bar for reduction modulo \(q^{-1}\).

\begin{lemma}\label{lem:reduction}
At either point the orthogonal projection onto any subspace is
regular and specializes to an orthogonal projection of the same rank.
Its image consists of the specializations of the regular vectors
in the subspace. This applies equally to spaces of matrices with
the matrix units orthonormal.
\end{lemma}
\begin{proof}
The leading terms of squared absolute values cannot cancel in a
sum. Thus a vector is regular exactly when its squared norm is,
and then both orthogonal components are regular. Apply this to
each basis vector. Idempotence, self-adjointness and trace survive
specialization. Every vector in the image lifts by applying the
projection to a constant vector.
\end{proof}

In particular we can reduce the spectral projections of \(B_i\),
even though \(B_i\) itself may have a pole. We obtain Watanabe's
rank-one rule \cite[Cor.~5.1.6, Rem.~5.1.8]{based},
\[
 \begin{array}{lc}
 \text{projection onto absolute weight }|a|=d &\longrightarrow D_{i,d}\\
 \text{multiplication by }\operatorname{sgn}(a)\text{ on weight }a
     &\longrightarrow\tilB_i .
 \end{array}
\]
Indeed for \(a\ne0\) the two eigenlines above reduce to the coordinate
axes. Appending \(i,i+1\) gives absolute weights \(|d-1|,d+1\),
respectively, as in \eqref{eq:foldwalk}. The sign persists unless
the weight becomes zero, when the sign vanishes. At \(a=0\) both
degrees become one and the sign operator swaps the two letters.
Starting from the empty word, the swap at the most recent
departure from zero therefore persists until the next return.
This is precisely \eqref{eq:lastdeparture}.

At \(1\) the \(B_i\) generate by commutators the orthogonal Lie
algebra for the form \(\operatorname{diag}(1,-1,1,\ldots)\).
The reflection \(S_N\) supplies the other component of \(\mathrm O_N\).
At infinity we use the operators \(\tilB_i,D_{i,d},S_a\) of
Lemma~\ref{lem:max}. The two actions have the same intertwiners in the following sense.

\begin{lemma}\label{lem:project}
For any two tensor powers or their \(\du\)-submodules, the Hom
dimension is the same over \(\mathbb C(q)\), at \(1\) and at infinity.
Every intertwiner at either point lifts to one regular there.
\end{lemma}
\begin{proof}
At \(1\) the Pieri rule \cite[Cor.~3.6(2)]{okada} indexes
the simple summands by oscillating tableaux. At infinity we have the
fibre spans. By Lemma~\ref{lem:max} both Hom dimensions for \(M_s,M_t\)
therefore count pairs of paths ending together,
\[
          \sum_{\mu\in\cO_N}|\Osc_s(\varnothing\to\mu)|\,
                              |\Osc_t(\varnothing\to\mu)|.
\]

Regard the generic Hom space as a subspace of rectangular matrices.
By Lemma~\ref{lem:reduction} its specialization has the generic
dimension. It consists of intertwiners at either point, since
intertwining the \(B_i\) also intertwines their spectral projections.
At infinity this includes the sums and signed differences of the spectral projections defining
$D_{i,d}$ and $\tilB_i$. Thus the generic dimension is bounded above by the common specialized
dimension. It suffices to attain that bound at $1$.

At \(1\) the pairings span \cite[Thm.~4.8(1)]{LZ}. To lift a
pairing, permute the inputs, contract paired inputs on the left,
insert paired outputs on the left and permute the outputs.
The order matters because of \eqref{eq:generators}.

For insertion use \(u=\sum_a(-q)^{1-a}\e_{aa}\) and for contraction
its adjoint. Indeed \(B_i u=0\) and \(S_Nu=u\).
For an adjacent swap use \(1-2p\), where \(p\) projects orthogonally
onto
\[
          \operatorname{span}\{\e_{ba}-q^{-1}\e_{ab}:a<b\}.
\]
This is a \(U\)-submodule. The coproducts shift one index at
a time, and the two terms cancel when the indices would coincide.
For instance, \(\Delta E_i\) sends both \(\e_{i+1,i}\) and
\(q^{-1}\e_{i,i+1}\) to \(\e_{ii}\).
Since \(U\) acts by an algebra closed under adjoints, \(p\) is a
\(U\)-intertwiner. It preserves content, and at \(1\) its image
is the alternating square. Hence \(1-2p\) lifts the swap in any
two adjacent positions.

For submodules use their orthogonal projections, which commute
with the action since their kernels are invariant as well. Extend a
specialized map by zero, lift and compose with the two projections.
This gives every specialized intertwiner. Applying the matrix
argument again gives equality of dimensions.
\end{proof}

\head{The type AI decomposition}
The earliest a path can reach \(\mu\) is time \(|\mu|\).
At that time every step has added a box and Proctor insertion
is ordinary insertion. We can use ordinary projections to find
all the new summands at once.

For a standard tableau \(T\) with at most \(N\) rows write
\(\Pi^\circ_T\) for the product of the ordinary \(U\)-isotypic
projections on prefixes of shapes \(\sh(T|_{[j]})\).
By the Pieri rule in type \(A\) it selects a simple
\(U\)-module of shape \(\sh T\). It reduces to projection onto the words recording \(T\). Indeed the crystal basis
splits by highest weight \cite[\S2.5]{based}, and the word components
are the recording classes \cite[\S2.2]{tableaux}.
Each such projection commutes with \(S_N\) since weight fixes
content at fixed degree. Thus \(\Pi^\circ_T\) is a \(\du\)-intertwiner.

\begin{proposition}\label{prop:crystal}
The simple \(\du\)-modules occurring in the tensor powers are
labelled by their endpoints \(\mu\in\cO_N\).
A simple summand \(W\) of label \(\mu\) has the absolute weight
maxima and signs of Lemma~\ref{lem:max}. Writing \(p_{t,\mu}\)
for the isotypic projection in \(M_t\), we have
\begin{equation}\label{eq:dimension}
 \dim W=|\Orb_N(\mu)|,\qquad
 \overline p_{t,\mu}\e_w=\ind[\sh H(w)=\mu]\,\e_w .
\end{equation}
\end{proposition}
\begin{proof}
All the actions are closed under adjoints, so invariant subspaces have invariant orthogonal
complements, and every module below is a direct sum of simple modules. By induction on $t$ we
construct, for each $\mu\in\Oh$ with $|\mu|\le t$, a simple module $Z_\mu$ inside $M_{|\mu|}$
whose reduction is the span of a single fibre ending at $\mu$. We also show that the $Z_\mu$ are
pairwise nonisomorphic, that every simple summand of $M_t$ is isomorphic to one of them, and
that $p_{t,\mu}$ is given by \eqref{eq:dimension}. For $t=0$ take $Z_\varnothing=M_0$.

We first treat the old labels. Let $|\mu|<t$ and $Z=Z_\mu$. The isotypic part $p_{t,\mu}M_t$ is
the sum of the images of all intertwiners $Z\to M_t$. By Lemma~\ref{lem:max}, the reduction of
$Z$ is isomorphic to the span of the fibre of every path in $M_t$ ending at $\mu$, by matching
equal tableaux. By Lemma~\ref{lem:project} each such isomorphism lifts to an intertwiner $Z\to
M_t$ that is regular at infinity. Its image lies in $p_{t,\mu}M_t$, so by
Lemma~\ref{lem:reduction} the image of $\overline p_{t,\mu}$ contains the span of every fibre
ending at $\mu$. Nothing else occurs, since Lemma~\ref{lem:project} gives
\[
 \dim\operatorname{End}_{\du}(Z)=1,\qquad
 \dim\operatorname{Hom}_{\du}(Z,M_t)=|\Osc_t(\varnothing\to\mu)|,
\]
so the dimension of $p_{t,\mu}M_t$ is the number of these fibres times $\dim Z=|\Orb_N(\mu)|$.
This proves \eqref{eq:dimension} for $\mu$.

For the new labels, let $\pi_t$ project onto the orthogonal complement of all the old isotypic
parts. By the previous step, its reduction keeps exactly the words $w$ with $|\sh H(w)|=t$, that
is, the words whose $t$ insertions all add a box. Each intertwiner and its adjoint preserve
every old isotypic part, so $\pi_t$ commutes with every $\Pi^\circ_T$, and $\pi_t\Pi^\circ_T$ is
a projection and an intertwiner. Its reduction projects onto the words recording $T$ whose
insertions all add a box. These insertions are ordinary by Proposition~\ref{prop:hi}, so the
path of such a word is the chain of shapes of $T$. Conversely every word with that path records
$T$. If $\sh T\in\Oh$, the reduction is therefore the span of the fibre of this chain. Otherwise
it is zero.

Let $\sh T\in\Oh$. By Lemma~\ref{lem:reduction}, the image of $\pi_t\Pi^\circ_T$ has dimension
$|\Orb_N(\sh T)|$. By Lemma~\ref{lem:project}, its endomorphism algebra has the same dimension
as that of its reduction, which is one by Lemma~\ref{lem:max}. So the image is simple. By the
same lemmas, two such images are isomorphic exactly when their reductions are, that is, exactly
for equal shapes. Choose one of them as $Z_\mu$ for each new shape $\mu$. The $\Pi^\circ_T$ sum
to the identity, so $\pi_t$ is the sum of the $\pi_t\Pi^\circ_T$, and $M_t$ is the sum of the
old isotypic parts and of these images. This completes the induction, including
\eqref{eq:dimension} for the new labels.

Finally, absolute weight projections in either list commute,
as the colour pairs are disjoint. They also commute with letter
parities, which only change signs of generators. Their joint ranks
survive reduction, giving both maxima and signs.
\end{proof}

\begin{theorem}[The type AI decomposition]\label{thm:lift}
For \(\Gamma=(\varnothing,\mu_1,\ldots,\mu_n)\) the projections
\begin{equation}\label{eq:path-projector}
 \Pi_\Gamma=\prod_{t=1}^n(p_{t,\mu_t}\otimes\id_{M_{n-t}})
 \qquad\text{satisfy}\qquad
 \overline\Pi_\Gamma\e_w=\ind[\Gamma(w)=\Gamma]\,\e_w .
\end{equation}
They are mutually orthogonal and sum to the identity. Each image
is simple of label \(\mu_n\). For equal endpoints, matching equal
tableaux on reduction lifts to a lattice-preserving \(\du\)-isomorphism.
\end{theorem}
\begin{proof}
A prefix projection is still an intertwiner on any longer prefix
by \eqref{eq:generators}. It therefore commutes with the isotypic
projection there. Their product tests every prefix label by
\eqref{eq:dimension}, and its rank is the dimension of a single
simple summand of the last label. Distinct paths give orthogonal
projections and their ranks sum to \(N^n\). The matching of tableaux
lifts by Lemma~\ref{lem:project} and its invertible reduction ensures
that the inverse preserves lattices.
\end{proof}

Thus at each step \(W\otimes X\) splits uniquely into nonisomorphic
summands, one for each extension of the path of \(W\).

At \(1\) the labels agree with the classical ones.
By Lemma~\ref{lem:project} a simple summand still has scalar
endomorphisms, so remains simple. Specialization preserves and
reflects isomorphisms of these summands and respects tensoring by \(X\). By the Pieri rule this gives a
rooted automorphism of the graph on \(\cO_N\). Distance from the
root gives size. The dimensions \(\binom{N+1}{2}-1\) and \(\binom N2\)
distinguish the shapes of size two. Every larger shape is the union
of its immediate predecessors of smaller size, or, for a single
predecessor, its unique rectangular completion.

In particular twisting by the determinant at \(1\) replaces \(\mu\)
by \(\sigma\mu\) \cite[\S2]{okada}. All the classical simple modules
here are self-dual. Indeed, in the compact orthogonal group each
element is conjugate to its inverse, by reflecting in its rotation
planes.

Now fix \(T\) of shape \(\lambda\).
At infinity the Proctor paths refine the ordinary recording classes
by Theorem~\ref{thm:record}. To compare the two decompositions before
reduction, project each ordinary summand onto the paths recording
its tableau. The resulting \(\du\)-intertwiner
\[
            \Phi=\sum_{\Gamma}\Pi_\Gamma\Pi^\circ_{Q(\Gamma)}
\]
reduces to the identity and hence is a lattice automorphism.
Orthogonality in each family gives
\[
      \Phi(\Pi^\circ_T M_n)
         =\bigoplus_{Q(\Gamma)=T}\Pi_\Gamma M_n .
\]
For label \(\mu\), the index of a summand is the tableau
\(P\in\mathcal P_N(\lambda,\mu)\) of Theorem~\ref{thm:B}.
On reduction its basis is indexed by \(R\in\Orb_N(\mu)\).
Thus the two indices are precisely the pair \((R,P)\) attached to
\(A=P_{\RS}(w)\) in Corollary~\ref{cor:split}.

\begin{corollary}\label{cor:mult}
Let $N\ge2$, let $\lambda$ be a partition with at most $N$ rows and let $\mu\in\Oh$. The
multiplicity of the simple $\Oo_N$-module of label $\mu$ in the restriction of the simple
$\GL_N$-module of highest weight $\lambda$ is $|\cP_N(\lambda,\mu)|$.
\end{corollary}
\begin{proof}
Suppose first that $N\ge3$. Put $n=|\lambda|$ and choose $T\in\SYT(\lambda)$. The projection
$\Pi^\circ_T$ preserves content, so its rank on each content space is the same at $1$ and at
infinity by Lemma~\ref{lem:reduction}. At infinity it selects the words recording $T$. By
Robinson--Schensted their content generating function is the Schur polynomial $s_\lambda$. At
$1$ the projection commutes with the classical raising and lowering operators and the diagonal
torus. Its image is therefore the simple $\GL_N$-module of character $s_\lambda$.

Over $\mathbb C(q)$, the last display and Theorem~\ref{thm:lift} show that the label $\mu$
occurs in $\Pi^\circ_T M_n$ once for each path $\Gamma$ ending at $\mu$ with $Q(\Gamma)=T$, that
is, by Theorem~\ref{thm:B}, once for each $P\in\cP_N(\lambda,\mu)$. By Lemma~\ref{lem:project}
these multiplicities are the same at $1$, where the labels are the classical ones.

For $N=2$ write $\lambda=(a,b)$ and $d=a-b$. The rotation weights of
$\det^b\otimes\operatorname{Sym}^d(\mathbb C^2)$ are $d,d-2,\ldots,-d$, each once.
Reflection pairs opposite nonzero weights $\pm r$ into the summand labelled $(r)$.
On the zero weight, when present, it acts by $(-1)^b$ since it interchanges
the two isotropic coordinates. These are precisely the choices in \eqref{eq:branching}.
Indeed, orthogonality permits at most one $1$ in a row of length $r>0$.
Parity fixes its number of ones at $a\bmod 2$,
so $\varepsilon_1=r-(a\bmod 2)$. With $r\equiv d\bmod 2$ the bound is
equivalent to $r\le d$. For even $d$ the remaining tableau is empty if
$b$ is even and the full column if $b$ is odd.
\end{proof}

\begin{remark}\label{rem:jk}
For $N\ge3$, Jang and Kwon gave a flagged Littlewood--Richardson rule for these multiplicities
\cite[Thm.~4.17]{JKflag}, and at the end of \cite[\S4.3]{tableaux} Watanabe suggests comparing
their multiplicity sets with his. By the end of Section~\ref{sec:comparison}, the sets
$\cP_N(\lambda,\mu)$ index his paths with a given recording tableau and a prescribed endpoint
$\mu$ of the lift. For a prescribed folded endpoint $\rho$, take the disjoint union over the
distinct lifts $\mu$ with $f\mu=\rho$. Choosing the recording tableau filled down successive
columns gives Watanabe's multiplicity set \cite[Cor.~4.3.2]{tableaux}.

We explain how the conditions \eqref{eq:branching} match Frohmader's version of the rule of Jang and Kwon \cite{frohmader}. Take
complements in an \(N\)-row rectangle of even width \(b\ge
\lambda_1+|\mu|\), writing \(\eta^c_j=b-\eta_{N+1-j}\).
Replacing \(\lambda\) by \(\lambda^c\) preserves orthogonal
multiplicities by self-duality and the even determinant twist.
In Frohmader's version the flag says exactly that
\(P\in\Orb_N(\mu)\) \cite[Def.~2.5(1), Lem.~5.15]{frohmader}.
For \(m=(m_i(P))_{i=1}^N\), the weight equation forces the inner
shape to be \((\lambda+m)^c\). Its rows must be even and its gap
at \(N-i\) must satisfy \cite[Prop.~4.27(2), Thm.~5.6(2)]{frohmader}
\[
 \lambda_i-\lambda_{i+1}+m_i(P)-m_{i+1}(P)\ge\varphi_i(P).
\]
His bottom-to-top row word is Knuth equivalent to \(\col(P)\).
Since \(\varphi_i-\varepsilon_i=m_i-m_{i+1}\), the gap test is
exactly the first condition of \eqref{eq:branching} and in particular
makes the inner shape a partition. Evenness gives the second condition.
\end{remark}

\section{Tensor reversal}\label{sec:reversal}

For $N\ge3$ we now give a second proof of $G_N(\ev T)=\sigma^\delta\rev G_N(T)$, independent of
the matching and of Theorem~\ref{thm:record}. The role of the edges that cross a cut is now
played by representations. At $q=1$ an invariant tensor pairs dual representations across the
cut, with a determinant twist for odd rows. The possible pairs are the same for general $q$,
whereas at $q=\infty$ we can read off the tableau and the sign.

\head{The invariant lines}
For \(\delta=0,1\) put
\[
 I_n^\delta=\{x\in M_n:B_i x=0\ \text{for all }i,\quad
                       S_Nx=(-1)^\delta x\}.
\]
At \(q=1\) these are the trivial and determinant isotypic spaces
for \(\mathrm O_N\). This already identifies their path summands
over \(\mathbb C(q)\).

Indeed, each nonzero vector in \(I_n^\delta\) spans a simple line.
Conversely, on any simple line each \(B_i\) vanishes since it
anticommutes with \(S_i\), and \(S_N\) acts by a constant sign.
As dimensions and labels are preserved at \(1\), we have
\begin{equation}\label{eq:invariants}
 I_n^\delta=p_{n,D_\delta}M_n
 =\bigoplus_{\Gamma\in\Osc_n(\varnothing\to D_\delta)}\Pi_\Gamma M_n .
\end{equation}
Thus specialization gives the entire classical isotypic space.
By Lemma~\ref{lem:terminal} and Theorem~\ref{thm:lift}, the lines
are indexed by \(\Gamma=G_N(T)\), \(T\in\cT_N^\delta(n)\).
The line of \(T\) reduces to the span of \(\e_{w_{\ev T}}\).
More precisely, $\Pi_\Gamma\e_{\myw}$ is a regular lift of $\e_{\myw}$ in that line. In the
reduction formula below, $\overline{\mathcal R}_n$ acts on the reduction of $I_n^\delta\cap
L_n$.
Write \(C\) for the operation of reversing a word and replacing each
letter \(a\) by \(\bar a=N+1-a\). On \(M_s\) give this operation a
weight depending only on the content \(\alpha\) of the word,
\[
 b(\alpha)=\sum_{a=1}^N(a-1)\alpha_a,\qquad
 r_s\e_w=(-q)^{b(\alpha)} C\e_w .
\]
Suppose \(I_n^\delta\ne0\). By \eqref{eq:parityspectral} each \(S_a\)
acts there by \((-1)^\delta\), so all occurring multiplicities
have parity \(\delta\). Thus \(n\equiv N\delta\bmod 2\) and
\(d=n(N-1)/2\) is integral. Reversing the content changes \(b\)
to \(2d-b\), so \(r_n^2=q^{2d}\id\). Put
\begin{equation}\label{eq:reversal}
                  \mathcal R_n=q^{-d}r_n .
\end{equation}

\begin{theorem}\label{thm:reversal}
On \(I_n^\delta\), the operator \(\mathcal R_n\) is an isometric
involution preserving \(I_n^\delta\cap L_n\). For
\(T\in\cT_N^\delta(n)\) and \(\Gamma=G_N(T)\),
\[
       \mathcal R_n(\Pi_\Gamma M_n)
       =\Pi_{\sigma^\delta\rev\Gamma}M_n
       =\Pi_{G_N(\ev T)}M_n .
\]
On reduction the sign is the same for every tableau,
\[
  \overline{\mathcal R}_n\,\e_{w_{\ev T}}
     =(-1)^d\e_{w_T}.
\]
\end{theorem}

\begin{figure}[!htbp]
\centering
\begin{tikzpicture}[x=0.95cm,y=0.83cm]
  \node[anchor=east] at (-0.32,2.7) {$\Gamma$};
  \node[anchor=east] at (-0.32,0.48) {$\sigma^\delta\rev\Gamma$};
  \fill[black!8] (0,2.38) rectangle (3.65,3.02);
  \fill[black!8] (0,0.16) rectangle (6.35,0.8);
  \draw[orth guide] (0,2.38) rectangle (10,3.02);
  \draw[orth guide] (0,0.16) rectangle (10,0.8);
  \draw[black,line width=0.65pt] (3.65,2.38) -- (3.65,3.02);
  \draw[black,line width=0.65pt] (6.35,0.16) -- (6.35,0.8);
  \node at (1.82,2.7) {$M_t$};
  \node at (6.82,2.7) {$M_{n-t}$};
  \node at (3.17,0.48) {$M_{n-t}$};
  \node at (8.17,0.48) {$M_t$};
  \node[above] at (3.65,3.02) {$\mu_t$};
  \node[below] at (6.35,0.16) {$\sigma^\delta\mu_t$};
  \draw[orth arrow] (3.65,2.22) --
    node[above right] {$\mathcal R_n$} (6.35,0.96);
\end{tikzpicture}
\caption{The cut after \(t\) factors of \(\Gamma\) falls after
\(n-t\) factors on reversal. The new prefix has label
\(\sigma^\delta\mu_t\), with the first column complemented in the
determinant sector.}
\label{fig:reversal-cut}
\end{figure}
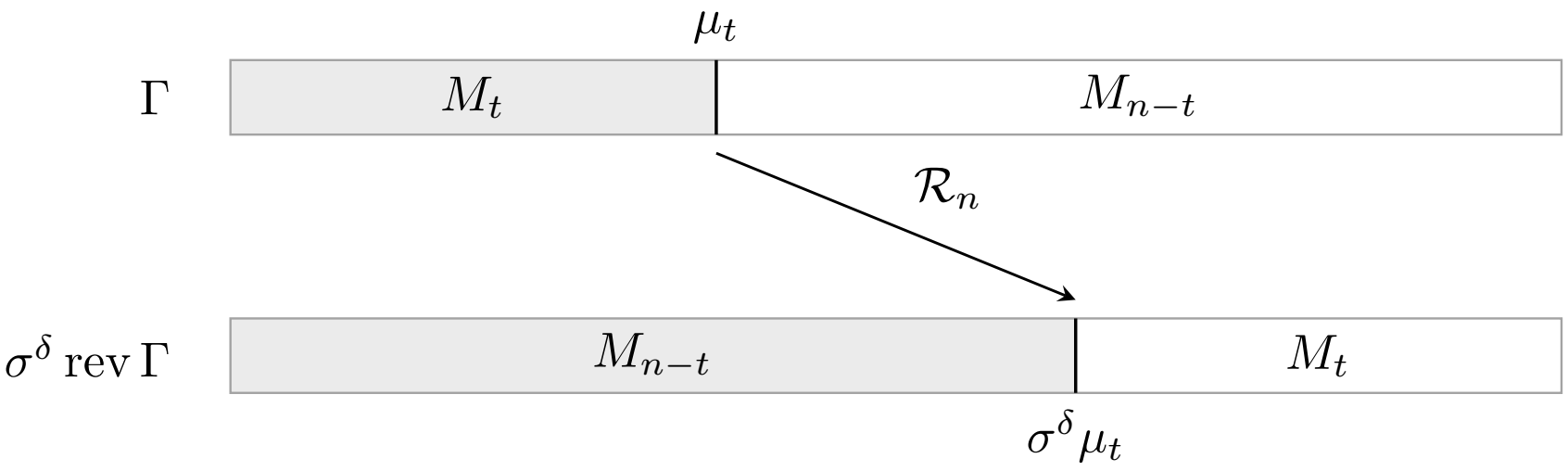

\head{Reversal and isotypic projections}
The weight in \(r_s\) makes the invariant equations reversible.
For \(j=N-i\), conjugation by \(r_s\) gives
\begin{equation}\label{eq:ordinarytwist}
 E_i\longmapsto-q^{-1}F_j,\qquad
 F_i\longmapsto-qE_j,\qquad K_i\longmapsto K_j^{-1}.
\end{equation}
This follows on one letter and then by the coproduct, since \(r_s\)
reverses the factors. Thus \(B_i\) goes to \(-K_jB_j\) and \(S_N\)
to \(S_1\). In particular \(\mathcal R_n\) preserves \(I_n^\delta\).

\begin{lemma}\label{lem:cut}
For \(t+s=n\), on \(I_n^\delta\) we have
\[
 \mathcal R_n(p_{t,\mu}\otimes1)
       =(p_{s,\sigma^\delta\mu}\otimes1)\mathcal R_n .
\]
\end{lemma}
\begin{proof}
Test the label \(\mu\) before reversal and \(\nu\) afterwards,
taking the projector of an absent label to be zero.
As Figure~\ref{fig:reversal-cut} suggests, these tests commute.
Indeed they act on disjoint blocks,
\begin{equation}\label{eq:blocks}
 P_\mu=p_{t,\mu}\otimes1,\qquad
 Q_\nu=\mathcal R_n^{-1}(p_{s,\nu}\otimes1)\mathcal R_n
       =1\otimes r_s^{-1}p_{s,\nu}r_s .
\end{equation}
Both preserve \(I_n^\delta\), since prefix projections are
intertwiners. Thus \(P_\mu Q_\nu p_{n,D_\delta}\) is an idempotent
with image \(P_\mu Q_\nu I_n^\delta\). Its factors are regular
at \(1\) by Lemma~\ref{lem:reduction} and the formula for \(r_s\).
Its rank is its trace, hence unchanged at \(1\).

At \(1\) the map \(r_s\) reverses the factors and applies
\(\e_a\mapsto(-1)^{a-1}\e_{\bar a}\) to each of them. This letter
map multiplies the defining form by \((-1)^{N-1}\), so is a scalar
times an orthogonal transformation. Both operations preserve the
classical isotypic spaces. Thus \(Q_\nu\) simply tests the label
\(\nu\) on the right.

For simple \(\mathrm O_N\)-modules \(V_\mu,V_\nu\) the possible
pairings are given by
\[
 \operatorname{Hom}_{\mathrm O_N}(\det^\delta,V_\mu\otimes V_\nu)
 \simeq\operatorname{Hom}_{\mathrm O_N}
       (V_\mu^*\otimes\det^\delta,V_\nu).
\]
By self-duality and the determinant twist \cite[\S2]{okada},
this vanishes unless \(\nu=\sigma^\delta\mu\), including when
the first column has height \(N/2\) and is fixed by \(\sigma\).
Consequently $P_\mu Q_\nu p_{n,D_\delta}=0$ at $1$ whenever $\nu\ne\sigma^\delta\mu$. Constancy
of rank gives the same vanishing over $\mathbb C(q)$. Summing in either index gives
$P_\mu=Q_{\sigma^\delta\mu}$ on $I_n^\delta$.
\end{proof}

\head{Reduction of the reversal operator}
Apply the lemma at every cut in \eqref{eq:path-projector}.
The image line has path \(\sigma^\delta\rev\Gamma\). To identify
its tableau, we must still understand reversal at infinity.
Even for \(N=3\), the involution \(\mathcal R_2\) sends
\(\e_{33}\) to \(q^2\e_{11}\), outside \(L_2\). Yet it fixes
\[
 u=\e_{11}-q^{-1}\e_{22}+q^{-2}\e_{33},
 \qquad I_2^0=\mathbb C(q)u,
\]
by exchanging the first and last terms. We first give the three terms equal coefficients.
On the span of words whose multiplicities all have parity \(\delta\),
define
\[
 \Theta\e_w=(-q)^{(b(\alpha)-b_0)/2}\e_w,\qquad
 b_0=\delta\binom N2 .
\]
The exponent is integral. In the example
\(\Theta u=\e_{11}+\e_{22}+\e_{33}\). In general the same change of scale
simplifies both reversal and the invariant equations. For
\(x\in I_n^\delta\) and \(y=\Theta x\),
\[
 \Theta\mathcal R_n x=(-1)^d Cy,\qquad
                  F_i y=K_i^{-1}E_i y\quad(1\le i<N).
\]
The first identity uses \(b(\rev\alpha)=2d-b(\alpha)\).
For the second, \(F_i\) raises \(b\) by one and \(E_i\) lowers it
by one. In any given output content the two inputs to
\(B_i x=0\) therefore differ in \(b\) by two. Substituting
\(x=\Theta^{-1}y\) changes the coefficient of \(E_iK_i^{-1}\)
from \(q^{-1}\) to \(-q^{-2}\), and
\(q^{-2}E_iK_i^{-1}=K_i^{-1}E_i\).

Fix \(i\). Decompose \(M_n\) orthogonally into
\(U_q(\mathfrak{sl}_2)\)-strings of colour \(i\), fixing the
positions and values of letters other than \(i,i+1\).
On a string of highest weight \(m\), with highest vector \(u_0\),
reflect the divided-power basis about its middle,
\[
 u_j=\frac{F_i^j u_0}{[1]_q\cdots[j]_q},\qquad
 J_i u_j=u_{m-j}\quad(0\le j\le m).
\]
We claim that every such reflection fixes the rescaled tensor,
\begin{equation}\label{eq:string-swap}
                         J_i y=y .
\end{equation}

Indeed \(F_i u_j=[j+1]_q u_{j+1}\) and
\(E_i u_j=[m-j+1]_q u_{j-1}\), with missing terms zero.
Hence \(J_i\) interchanges \(E_i,F_i\) and inverts \(K_i\),
so preserves the equation \(F_i y=K_i^{-1}E_i y\).

All weights \(\alpha_i-\alpha_{i+1}\) in \(y\) are even.
Hence only strings of even highest weight \(m=2h\) contribute. Write the component of \(y\)
in such a string as \(\sum a_j u_j\). For \(0<j<m\) its equation is
\[
 [j]_q a_{j-1}=q^{2j-m}[m-j]_q a_{j+1}.
\]
At the middle this gives \(a_{h-1}=a_{h+1}\) if \(h>0\).
Thus \(y\) and \(J_i y\) agree at the middle and its neighbours.
The equation determines all remaining coefficients outwards,
proving \eqref{eq:string-swap}.

The reflection is an isometry. Indeed
\(F_i^*=q^{-1}E_iK_i^{-1}\) gives
\[
 \frac{\|u_{j+1}\|^2}{\|u_j\|^2}
     =q^{2j+1-m}\frac{[m-j]_q}{[j+1]_q}.
\]
The ratios at \(j\) and \(m-1-j\) are reciprocal, giving equal
norms at opposite positions. Thus \(J_i\) preserves \(L_n\).
At ordinary weight \(g=\alpha_i-\alpha_{i+1}\ge0\) it takes \(g\) Kashiwara lowering steps,
and at weight \(-g\) it takes \(g\) raising steps. On reduction
it therefore permutes words within each ordinary recording class
\cite[\S2.5]{based}, \cite[\S2.2]{tableaux}.

Choose any sequence of adjacent swaps reversing the alphabet
and let \(J\) be the corresponding product of reflections.
Each \(J_i\) swaps the two multiplicities in positions \(i,i+1\),
so \(CJ\) preserves content and commutes with \(\Theta\). Since \(Jy=y\),
\[
 \Theta\mathcal R_n x=(-1)^d Cy=(-1)^d CJy=(-1)^d \Theta CJx .
\]
Cancelling \(\Theta\) gives the factorization
\[
           \mathcal R_n\big|_{I_n^\delta}
                   =(-1)^d CJ\big|_{I_n^\delta}.
\]
Thus \(\mathcal R_n\) is an isometry preserving the invariant
lattice, although the change of scale need not preserve it.
The restriction of \(J\) to invariants is independent of the
chosen sequence.

On reduction \(J\) preserves recording and \(C\) evacuates it
by \eqref{eq:suffix}. Hence \(CJ\) sends \(\e_{w_{\ev T}}\) to a
word recording \(\ev T\). In the reduced invariant basis the only
such word is \(w_T\), by Lemma~\ref{lem:terminal} and \eqref{eq:RSrow}. This proves the
sign formula. Since distinct path lines have distinct reductions,
the line found at the cut is precisely that of \(\ev T\). We have
proved Theorem~\ref{thm:reversal} and recovered
\(G_N(\ev T)=\sigma^\delta\rev G_N(T)\).

\begin{samepage}
For the two tableaux on the first page \(N=3\) and \(d=6\),
so the sign is positive. The bars mark the corresponding cuts.
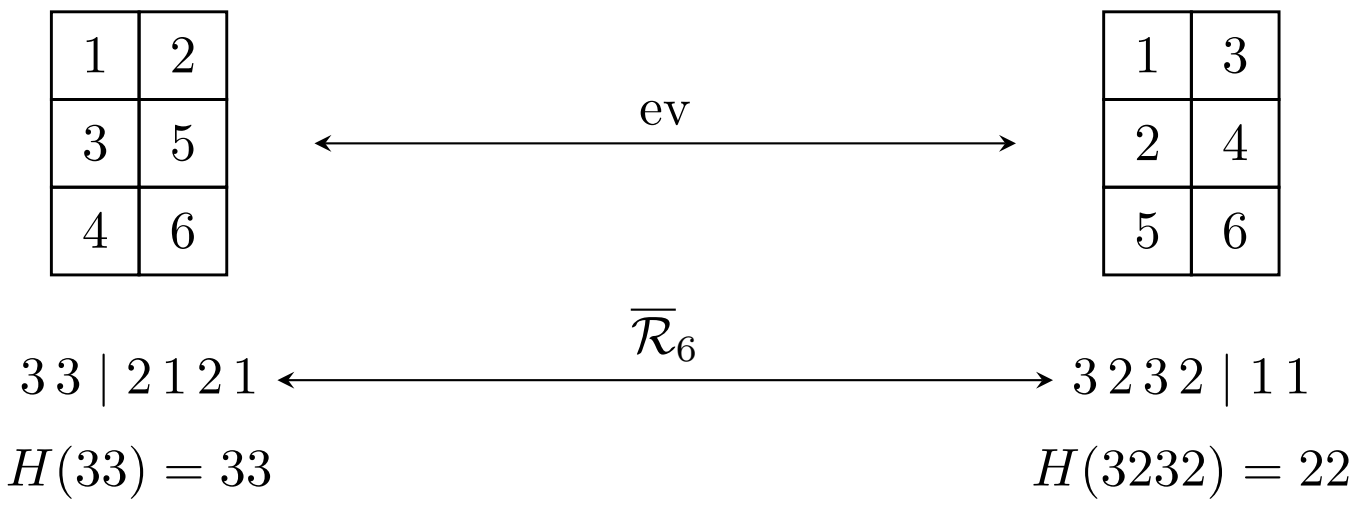
\begin{center}
\begin{tikzpicture}[x=.58cm,y=.58cm]
 \foreach \x/\a/\b/\c/\d in {0/2/3/5/4,12/3/2/4/5} {
   \OrthFigureCell{\x}{3.6}{1}
   \OrthFigureCell{\x+1}{3.6}{\a}
   \OrthFigureCell{\x}{2.6}{\b}
   \OrthFigureCell{\x+1}{2.6}{\c}
   \OrthFigureCell{\x}{1.6}{\d}
   \OrthFigureCell{\x+1}{1.6}{6}
 }
 \draw[<->,>=stealth] (3,3.1) -- node[above] {\(\ev\)} (11,3.1);
 \node (w) at (1,.4) {\(3\,3\mid 2\,1\,2\,1\)};
 \node (v) at (13,.4) {\(3\,2\,3\,2\mid 1\,1\)};
 \draw[<->,>=stealth] (w) -- node[above] {\(\overline{\mathcal R}_6\)} (v);
 \node at (1,-.65) {\(H(33)=33\)};
 \node at (13,-.65) {\(H(3232)=22\)};
\end{tikzpicture}
\end{center}
The two tableaux $33$ and $22$ of the example in Section~\ref{sec:split} have exchanged places.
Their common shape $(2)$ is the one given by the crossing edges $14$ and $26$ in the
introduction.
\end{samepage}

\section*{Statements and declarations}

\emph{Funding.} This research received no specific funding. \emph{Competing interests.} The
author has no competing interests to declare. \emph{Data availability.} The proofs do not rely
on external data.

\setlength{\parskip}{0pt}

\end{document}